\documentclass[11pt,reqno,a4paper]{amsart}
\usepackage[T1]{fontenc}
\usepackage{lmodern}
\usepackage{amssymb,mathtools,graphicx,booktabs,microtype}
\usepackage[margin=26mm,top=28mm,bottom=29mm,headheight=14pt,headsep=13pt]{geometry}
\usepackage{xcolor,needspace}
\definecolor{navy}{RGB}{19,58,87}
\definecolor{teal}{RGB}{0,85,87}
\usepackage[unicode,colorlinks=true,linkcolor=navy,citecolor=teal,urlcolor=teal,
  bookmarksnumbered=true]{hyperref}
\hypersetup{pdftitle={Sharp area bounds for immersed minimal annuli in a slab},
            pdfauthor={Dmitry Zhigalov}}
\ifdefined\pdfinfoomitdate\pdfinfoomitdate=1\fi
\ifdefined\pdftrailerid\pdftrailerid{}\fi
\numberwithin{equation}{section}
\newtheorem{theorem}{Theorem}[section]
\newtheorem{proposition}[theorem]{Proposition}
\newtheorem{lemma}[theorem]{Lemma}
\newtheorem{corollary}[theorem]{Corollary}
\theoremstyle{remark}

\newcommand{\R}{\mathbb R}
\newcommand{\C}{\mathbb C}
\newcommand{\dd}{\mathrm d}
\newcommand{\ddt}{\,\dd t}
\newcommand{\ii}{\mathrm i}
\newcommand{\Hop}{\mathbf{H}}
\newcommand{\Dg}{\mathcal{D}_g}
\newcommand{\Fv}{F_3}
\newcommand{\Area}{\mathcal A}
\newcommand{\cat}{A_{\mathrm{cat}}}
\newcommand{\av}[1]{\left\langle #1\right\rangle}
\newcommand{\sumn}{\sum_{\substack{n\ge3\\ n\ \mathrm{odd}}}}
\newcommand{\nrm}[1]{\left\|#1\right\|}
\newcommand{\lead}[1]{\par\smallskip\noindent\textit{#1.}\enspace}
\newcommand{\sect}[1]{Section~\ref{#1}}
\allowdisplaybreaks[1]
\title[Sharp area bounds for minimal annuli]{Sharp area bounds for\\immersed minimal annuli in a slab}
\author{Dmitry Zhigalov}
\date{}

\begin{document}
\lefthyphenmin=2\relax
\righthyphenmin=3\relax
\begin{abstract}
We determine the least area of an immersed minimal annulus spanning a slab in
$\mathbb R^3$ under the sole additional requirement that one of its interior
horizontal sections be a figure eight. If $W$ denotes a vertical catenoidal waist
of least area in the same slab and $A$ denotes area counted with multiplicity,
then every such annulus $X$ satisfies the sharp inequality $A(X)\ge C_*A(W)$,
where $|C_*-1.85977292114650642187954|<10^{-23}$. The extremal annulus, which is
unique up to reparametrization and symmetries of the slab, has vertical flux and
exactly one transverse double point on every horizontal section.

The distinction between zero and nonzero winding of the Gauss map $g$ emerges from
the equation $(\log g)''=0$ in the conformal height coordinate, common to both
aligned spinor branches of the author's cofactor operator $\mathbf H$. In each
winding class $k\ne0$, the centered catenoidal cover uniquely minimizes area at
fixed vertical component of flux, and optimization over this component selects the
$|k|$-fold cover of $W$. At $k=0$, however, the same equation forces the
horizontal tangent to be constant, so that no section can close. Retaining the
horizontal period constraint in the Fourier reduction, we construct a stationary
point by a computer-assisted argument and use a global quadratic estimate to prove
that it uniquely minimizes area in this class.

When horizontal reflection fixes the waist pointwise, the second and fourth
spectral moments of its unit tangent yield area bounds on every symmetric subslab,
with the fourth moment controlling the mean square of the alignment defect. In
particular, the noncatenoidal members of Matinpour's reflected family of degree
two have strictly greater area than the centered double catenoidal cover of the
same flux.
\end{abstract}
\maketitle

\section{Introduction}

Among the vertical catenoidal waists spanning a slab, one has the property that every
ray from its center to either boundary circle is tangent to the catenoid. Bernstein
and Breiner \cite{BB} proved that this waist minimizes area among all embedded minimal
annuli spanning the slab. Allowing self-intersections separates the problem into
distinct variational classes according to the turning number of a horizontal section.
In the class of turning number zero, the decisive question is how much additional area
is required for the section to close.

Let $\Omega_H=\{x\in\R^3:|x_3|<H/2\}$, where $H>0$. We consider regular minimal
immersions $X$ in two settings. Either $X$ is a proper immersion of the open annulus
into $\Omega_H$, or $X$ is a $C^2$ immersion of a compact annulus with one boundary
component on each of the two bounding planes. In both settings we allow
self-intersections and leave the boundary curves free. Throughout the paper we
minimize the parametrized area $A(X)=\int\dd A_X$, reserving the discussion of the
Hausdorff measure of the image for \sect{sec:image}.

Since the infimum in each class is finite, we may restrict attention to immersions of
finite parametrized area. As we show in \sect{sec:height}, this assumption suffices to
obtain a global conformal height coordinate even for a proper immersion of the open
annulus. Each horizontal section is consequently a regular closed curve whose turning
number agrees, up to orientation, with the degree $k$ of the complex Gauss map $g$
about the origin. We write $\Area_k$ for the class of finite-area immersions of degree
$k$ and denote by $W$ the centered vertical catenoidal waist of least area in the
slab. Its area is given by
\begin{equation}\label{eq:cat}
 \cat=\pi H^2 f_c,\qquad
 f_c=\frac{T_c+\sinh T_c}{T_c^2},\qquad T_c\tanh(T_c/2)=2,\quad T_c>0 .
\end{equation}

\begin{theorem}[Area by winding number]\label{th:main}
For each integer winding number $k$, the minimum is given by
\begin{equation}\label{eq:main}
 \min_{X\in\Area_k}\frac{A(X)}{\cat}
   =\begin{cases}
       |k|,& k\ne0,\\
       C_*,& k=0 ,
     \end{cases}
 \qquad |C_*-1.85977292114650642187954|<10^{-23}.
\end{equation}
When $k\ne0$, the minimum is attained by the $|k|$-fold cover of $W$, whereas for
$k=0$ the minimizing annulus has exactly one transverse double point and no other
self-intersection on each horizontal level. In every winding class the minimizer is
unique up to reparametrization and Euclidean symmetries preserving the slab, and its
flux is vertical even though the minimization imposes no restriction on the magnitude
of the flux.
\end{theorem}

\begin{corollary}[Figure-eight sections]\label{cor:eight}
If some parametrized interior horizontal section has exactly one pair of distinct
parameters with the same image and the two corresponding tangents are transverse, then
$A(X)\ge C_*\cat$. The constant remains optimal when this condition is imposed on
every section, even with the additional requirement that the flux be vertical.
\end{corollary}
\begin{proof}
Smoothing the crossing in accordance with the orientation produces two simple closed
curves, each of turning number $\pm1$. Since the turning angles introduced by the
smoothing cancel, the original turning number is the sum of the two new ones, so $k$
belongs to $\{-2,0,2\}$. By Theorem~\ref{th:main} and the strict inequality $C_*<2$,
only the degree-zero minimizer can attain the bound. It does so even when every
section is required to be a figure eight and the flux is prescribed to be vertical.
\end{proof}

\subsection{How the cofactor operator led to the comparison}\label{sec:origin}
The question that led to the present work arose from the cofactor operator $\Hop$
introduced in the author's 2019 preprint \cite[(2.1)--(2.4)]{Z}. We use boldface to
distinguish this operator from the height $H$ of the slab. Differentiating an
evolution of the form $w_\tau=\Hop w$ decomposes the acceleration into two vectors,
\[
                 w_{\tau\tau}=\Hop_\tau w+\Hop^2w .
\]
The geometric problem posed in \cite[(3.4), Fig.~2]{Z} concerns evolutions for which
both vectors are nonzero and lie on the same line. The discussion of conformal modulus
in \cite[p.~7]{Z} suggested asking how the departure from alignment can be measured by
the excess of area over the catenoidal minimum. In the slab problem the question has a
further variational aspect, since the conformal width of the annulus is itself free to
vary.

The two aligned branches of $\Hop$ derived in \sect{sec:obstruction} can represent the
same catenoid even though their acceleration multipliers are $1$ and $25$. To
understand what the branches have in common, we express their alignment condition in
the conformal height coordinate of the immersion. Both lead to the equation $(\log
g)''=0$, and periodicity forces the slope $k$ of $\log g$ to be an integer. Every
nonzero slope gives a catenoidal cover, whereas at slope zero the horizontal tangent
is constant and the section cannot close.

The obstruction at slope zero led us to ask how much area is required to produce
enough angular variation for the section to close. By retaining the horizontal period
in the Fourier minimization, we can determine this cost exactly. In this way $\Hop$
suggested both the family of comparison surfaces and the differential $(\log g)''$
that measures the failure of alignment. Once these have been identified, the Gauss
map, the period condition and convexity suffice to carry out the comparison for every
competitor, whether or not a lift to the cofactor system has been chosen.

\subsection{Relation to the slab problem}
The characterization of the embedded minimizer by Bernstein and Breiner \cite{BB}
rests on the length convexity inequality of Osserman and Schiffer \cite{OS} for doubly
connected minimal surfaces. Under an orientation hypothesis on the horizontal
sections, Choe and Daniel \cite[Theorem~3.2]{CD} obtained an area comparison by
applying convexity to the logarithmic modulus of the Gauss map. In Problem~2 they ask,
in particular, whether the same lower bound with factor one holds for annuli with
figure-eight sections. Corollary~\ref{cor:eight} gives the optimal factor for annuli,
leaving open the broader question in \cite{CD} for other topologies and nonorientable
surfaces.

For degree-zero annuli with vertical flux and a shortest horizontal section in the
interior, Matinpour \cite[Theorem~4.3]{M} proves a strict area comparison and
concludes by asking which annuli minimize area in this class. Theorem~\ref{th:main}
identifies the minimizer when the flux magnitude is free to vary. Determining the
minimum at each prescribed magnitude remains a separate problem. In
Section~\ref{sec:rational} we show why our minimizer cannot arise from the explicit
rational data of \cite[Theorem~4.1]{M}. For nonzero winding we obtain the dependence
on the degree by retaining the exact mean slope in the argument of \cite{CD}.

\subsection{Area excess and bending at a reflected waist}
To describe how the geometry of the waist enters the comparison, fix the vertical
component $F_3$ of the flux and suppose that the immersion meets the middle plane
orthogonally along a waist fixed pointwise by reflection. Set $a=F_3/(2\pi)$ and
$m=|k|$, and orient the waist so that its signed curvature $\kappa$ has integral $2\pi
k$. For $0<r\le H/(2a)$, write $A_X(r)$ for the area in the subslab $|x_3|<ar$ and,
when $m\ge1$, let $A_{m,a}(r)$ denote the corresponding area of the centered $m$-fold
catenoidal cover with the same vertical flux. The curvature variance of the waist then
gives the lower bound
\begin{equation}\label{eq:introgap}
 A_X(r)-A_{m,a}(r)\ \ge\ \frac{4\pi a^2}{3}\,r^3 V,\qquad
 V=\frac{a}{2\pi}\int_{\rm waist}(\kappa-k/a)^2\,\dd\ell .
\end{equation}
Taking $q=\sqrt{k^2+V}$, we obtain from Theorem~\ref{th:reflected} the stronger
estimate $A_X(r)\ge\mathcal B(q,r)$, where $\mathcal B(q,r)=\pi a^2(2r+\sinh(2qr)/q)$.
The refinement in Corollary~\ref{cor:fourth} involves the fourth moment of the Fourier
distribution of the unit tangent to the waist. More precisely, if the $p_n$ are the
squared moduli of its Fourier coefficients in normalized arclength, then
\[
 A_X(r)-\mathcal B(q,r)
 \ \ge\ \frac{4\pi a^2}{15}r^5
           \left(\sum_{n\in\mathbb Z}n^4p_n-q^4\right).
\]
Whereas the cubic term measures the variance of curvature, the fifth-order term also
controls its angular derivative and hence the mean square of the alignment defect
introduced in \sect{sec:obstruction}. Both coefficients are sharp in the limit
$r\downarrow0$.

For the reflected noncatenoidal data of \cite[Proposition~3.2, pp.~1114--1116]{M}, the
area and the lengths of all horizontal sections away from the waist strictly exceed
the corresponding quantities for the centered double cover with the same total flux.
This reverses the comparisons proposed in \cite[Proposition~3.3 and Theorem~3.4,
pp.~1116--1119]{M} for that construction. The difficulty arises because the reflected
data cannot satisfy the strict differential inequality of \cite[Theorem~3.1]{M}. In
Section~\ref{sec:comparison} we identify the obstruction and prove the existence
assertion of that theorem once reflection symmetry is dropped.

The position of the comparison waist matters here. We center it in the slab, whereas
the question in \cite[p.~1104]{M} places it at a shortest level of the competitor.
Without symmetry the two planes need not coincide.

\begin{figure}[tb]
\centering
\includegraphics[width=.98\linewidth]{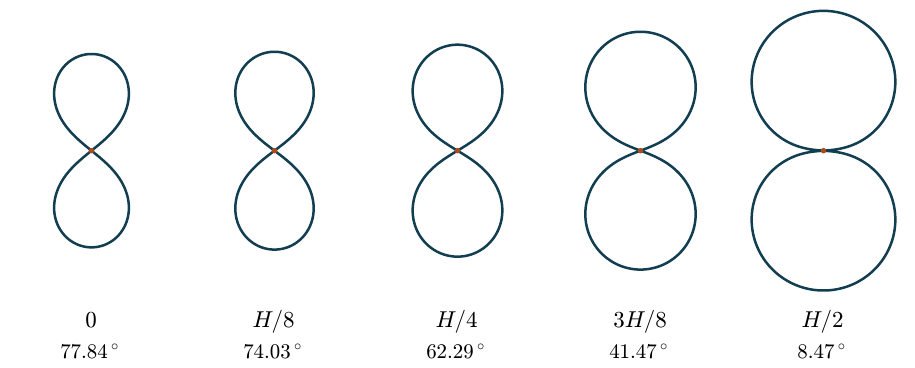}
\caption{Horizontal sections of the degree-zero reference series at a common scale,
labeled by height and by the acute angle between the crossing tangents. To draw the
sections we subtract the computed mean tangent before integrating. The proof of
transversality for the exact minimizer is given in Section~\ref{sec:crossing}.}
\label{fig:levels}
\end{figure}

\subsection{The exceptional minimizer}
In the conformal coordinate $z=s+\ii\theta$, where the angular variable $\theta$ has
period $2\pi$, the Weierstrass representation of the degree-zero minimizer takes the
form
\begin{equation}\label{eq:shape}
 \begin{aligned}
 x_*(z)&=\sum_{n\ge1,\ n\ \mathrm{odd}}b_n^*\sinh(nz),\qquad
 g_*(z)=\exp x_*(z), \qquad |s|<h_*,\\
 X_*&=\operatorname{Re}\int \frac{H}{4h_*}
       \big(g_*^{-1}-g_*,\ \ii(g_*^{-1}+g_*),\ 2\big)\,\dd z .
 \end{aligned}
\end{equation}
The stationary equations \eqref{eq:stat}, together with the localization asserted in
Proposition~\ref{prop:attain}, determine the real coefficients and the half-width
uniquely. The approximate values of the half-width and the first three coefficients
are
\[
 h_*\simeq0.6049921421,\qquad
 b_1^*\simeq2.41970928,\qquad b_3^*\simeq-0.03832340,\qquad
 b_5^*\simeq0.00370480 .
\]
Writing $\av{q}=(2\pi)^{-1}\int_0^{2\pi}q(\theta)\,\dd\theta$ for the angular mean, we
can express the optimal constant exactly as
\begin{equation}\label{eq:exact}
 C_*=\frac{1+\int_0^1\av{\cosh(2\operatorname{Re}x_*(h_*t+\ii\theta))}\ddt}
 {2h_* f_c}.
\end{equation}

\subsection{Proof strategy}
In degree zero the central difficulty is to quantify the cost of closing a horizontal
section. We begin by using Miura's multiplicity inequality \cite{Miura} to restrict
the range of conformal widths. We then compare an arbitrary competitor with the
projection of its angle onto the odd sine modes. Since the projected section need no
longer close, we retain one real period constraint and introduce a Lagrange multiplier
that depends on the width.

The choice of this multiplier allows a single quadratic comparison to hold throughout
the remaining range of widths. To establish it, we separate the fundamental amplitude
from the higher modes in the period estimate and take a supporting line to the convex
function $\cosh(2u)-2u^2$ at a fixed profile. The resulting expression can be
estimated by completing two squares, one in the fundamental amplitude and the other in
the norm of the higher modes.

The same comparison serves two purposes. Applied first at a finite trigonometric
polynomial, it confines the constrained minima of the finite-dimensional problems to a
small neighborhood of that polynomial. A compactness argument in weighted sequence
spaces then yields an exact stationary point, at which a second application proves
global minimality and rigidity.

The computer-assisted part of the proof uses interval arithmetic. The ancillary files
supply the numerical input, two implementations of the polynomial certificate and an
exact rational check of the quadratic comparison. Separate calculations verify
examples of the cofactor identities and illustrate the degree-two comparison by direct
integration.

\section{Cofactor alignment and area in nonzero degree}\label{sec:geometry}
\subsection{Conformal height coordinates}\label{sec:height}
With the conormal oriented upward, let $\Fv$ denote the positive vertical component of
the flux and put $a=\Fv/(2\pi)$. We claim that the annulus admits conformal
coordinates $z=s+\ii\theta$, with $|s|<h=H/(2a)$ and $\theta\bmod 2\pi$, in which
$X_3=as$. For a compact annulus this follows from uniformization and uniqueness for
the harmonic Dirichlet problem. The height has slope $a$ because the conormal
multiplied by the arclength element is $X_s\,\dd\theta$.

To see why the same argument applies to a proper immersion of the open annulus,
consider a closed subslab strictly inside the given slab. If the horizontal
coordinates were unbounded there, one could center infinitely many disjoint balls of a
common positive radius on the surface, all contained in the original slab. The
monotonicity formula for minimal surfaces would then contradict finiteness of the
area. Properness therefore makes the preimage of each such subslab compact.

Since a collar of either end is connected, the height approaches a single bounding
plane at that end, and the maximum principle forces the two limiting planes to be
distinct. A puncture in the conformal annulus would allow the bounded height function
to extend harmonically across it and attain an interior extremum. Both ends are thus
nondegenerate, and the conformal annulus is a finite cylinder on which height is
linear.

\lead{Gauss map}The holomorphic null vector $Y=X_s-\ii X_\theta$ has third component $Y_3=a$, so the
identity $(Y_1+\ii Y_2)(Y_1-\ii Y_2)=-a^2$ shows that $g=-(Y_1+\ii Y_2)/a$ is
holomorphic, finite and nowhere zero. Writing $g=e^{u+\ii v}$ on the universal cover,
we obtain
\[
 Y=\frac a2\big(g^{-1}-g,\ \ii(g^{-1}+g),\ 2\big),\qquad
 \dd\ell^2=a^2\cosh^2 u\,(\dd s^2+\dd\theta^2).
\]
In particular, the argument of the horizontal tangent is $v-\pi/2$. If $\av{\cdot}$
denotes the normalized angular average, the Cauchy--Riemann equations give
\begin{equation}
 \partial_s\av u=\av{v_\theta}=k,\qquad \av u=ks+c. \label{eq:mean}
\end{equation}
This is the mean-slope argument of \cite[proof of Theorem~3.2]{CD} with the exact
rotation number retained. Since height is linear in the cylinder coordinate, all
horizontal levels are regular.

Identifying horizontal vectors with complex numbers, we find that
\begin{equation}\label{eq:horizontal}
 (X_\theta)_{\rm hor}=-\ii a\cosh u\,e^{\ii v},\qquad
 (X_s)_{\rm hor}=-a\sinh u\,e^{\ii v}.
\end{equation}
The horizontal section closes precisely when $\av{\cosh u\,e^{\ii v}}=0$, and its
horizontal flux is $-2\pi a\av{\sinh u\,e^{\ii v}}$. Both period integrals are
independent of $s$ by holomorphicity and periodicity of $Y$, so it suffices to impose
closure at a single level. For the area functional we adopt the normalization
\begin{equation}\label{eq:energy}
 E=\frac1{2h}\int_{-h}^h\av{\cosh(2u)}\,\dd s,\qquad
 F=\frac{A(X)}{\pi H^2}=\frac{1+E}{2h}.
\end{equation}

\subsection{The cofactor operator and its two derivative terms}\label{sec:cofactor}
We now give a complex spinor realization of the product construction in
\cite[(2.1)--(2.4)]{Z} to explain the choice of comparison maps. The fixed-flux
argument in \sect{sec:fixed} depends only on the height coordinates and may be read
independently of this local calculation.

\lead{The five products}
Write $Z=(U_1,U_2,U_3,V_1,V_2,V_3)^{\mathsf T}$ for the column obtained by stacking
two triples with nonzero entries. Of the six products $U_iV_j$ with $i\ne j$, we omit
$U_1V_2$ and arrange the remaining five in the order
\[
 \Phi(Z)=(U_3V_2,U_3V_1,U_2V_1,U_2V_3,U_1V_3).
\]
Set $S_0=\operatorname{diag}(I_3,-I_3)$ and $m=U_2U_3V_1V_3$. With the sign chosen by
the first component, the signed maximal minors of $D_Z\Phi$ form the column $mS_0Z$.
Indeed, the kernel equations for a variation $(\dot U,\dot V)$ identify the ratios
$\dot U_i/U_i$ and $-\dot V_j/V_j$ along the path $V_2,U_3,V_1,U_2,V_3,U_1$. It
follows that $S_0Z$ spans the kernel. To determine the proportionality factor, delete
the first column and expand successively from the last row, obtaining $U_1m$ as the
first signed cofactor.

Normalizing the Jacobian of the cofactor column gives
\begin{equation}\label{eq:Hop}
 \Hop(Z)=m^{-1}D_Z(mS_0Z)
        =S_0+(S_0Z)\frac{\dd m}{m}.
\end{equation}
Here the last factor is a row covector. It is essential to take all six partial
derivatives before restricting the variables to a coefficient path. To make this
distinction explicit, fix two triples $\alpha,\beta$ with nonzero entries and a local
nonvanishing holomorphic function $\rho(\tau)$, and put
\[
 Z=(\sqrt\rho\,\alpha,\beta/\sqrt\rho),\qquad
 w=(P\alpha,Q\beta),\qquad \chi=(P,Q)^{\mathsf T}.
\]
Although all six products remain constant along $Z$, the vector $w$ evolves
independently of this path. Since $(\dd m/m)w=2P/\sqrt\rho+2Q\sqrt\rho$, restricting
the evolution $w_\tau=\Hop(Z)w$ to the fixed plane gives
\begin{equation}\label{eq:Htwo}
 \chi_\tau=\Hop_2\chi,\qquad
 \Hop_2=\begin{pmatrix}3&2\rho\\-2/\rho&-3\end{pmatrix},
 \qquad \Hop_2^2=5I_2 .
\end{equation}

\lead{The geometric data}
In a local holomorphic coordinate $\tau$, the Weierstrass differential introduced in
\sect{sec:height} takes the spinor form
\begin{equation}\label{eq:spin}
 Y\,\dd z=(P^2-Q^2,\,\ii(P^2+Q^2),\,2PQ)\,\dd\tau,\qquad
 g=Q/P,\qquad \omega=a\,\dd z=2PQ\,\dd\tau .
\end{equation}
To obtain this representation, choose a local square root of $P^2=a(\dd
z/\dd\tau)/(2g)$ and set $Q=gP$. We call a choice of these data together with a
function $\rho$ satisfying \eqref{eq:Htwo} a \emph{lift}. Following the collinearity
condition of \cite[(3.4)]{Z}, we say that the lift is \emph{strictly aligned} if the
vectors $(\Hop_2)_\tau\chi$ and $\Hop_2^2\chi$ are everywhere nonzero and collinear
over $\C$ on the patch. Since the second vector equals $5\chi$ in this plane, the
common line is prescribed, and alignment imposes a further restriction on the
first-order evolution.

\subsection{From alignment to the logarithm of the Gauss map}\label{sec:obstruction}
Although $x=\log g$ is defined only locally in general, its second derivative
\begin{equation}\label{eq:Dg}
                 \Dg=x''(z)=\partial_z(g'/g)
\end{equation}
is single-valued on the cylinder and extends across the critical points of $g$. Here
and below a prime on $x$ denotes differentiation in the normalized height coordinate
$z$. We call $\Dg$ the \emph{alignment defect} in this coordinate because its
vanishing characterizes precisely when the data admit aligned lifts.

\begin{proposition}[Aligned lifts in the height coordinate]\label{prop:alignment}
On a connected open patch where $g$ is nonconstant, a strictly aligned lift exists
near every point if and only if $\Dg\equiv0$. In that event \eqref{eq:Htwo} admits two
aligned branches satisfying $\chi_{\tau\tau}=\gamma^2\chi$ with $\gamma=1,5$, both of
which realize the prescribed data $g$ and $\omega$.
\end{proposition}
\begin{proof}
To identify the two branches, write $\nu=\rho g$ and use \eqref{eq:Htwo} to obtain
\[
 \frac{P_\tau}{P}=3+2\nu,\qquad
 \frac{Q_\tau}{Q}=-3-2/\nu,\qquad
 (\Hop_2)_\tau\chi=2\frac{\rho_\tau}{\rho}
                   \binom{\nu P}{\nu^{-1}Q}.
\]
Since the first derivative term is required to be nonzero, we can exclude
$\rho_\tau=0$. Collinearity with $5\chi$ then forces $\nu=\nu^{-1}$, so on a connected
lift $\nu$ has a fixed value $\sigma\in\{-1,1\}$. Setting $\gamma=3+2\sigma$, we
obtain
\[
 P_\tau=\gamma P,\quad Q_\tau=-\gamma Q,\quad
 x_\tau=-2\gamma,\quad (PQ)_\tau=0 .
\]
It follows from \eqref{eq:spin} that $z$ is affine in $\tau$ and hence that $\Dg=0$.
The contributions of the two derivative terms on the two branches are
\begin{equation}\label{eq:split}
\begin{array}{c|c|ccc}
 \sigma&\gamma&(\Hop_2)_\tau\chi&\Hop_2^2\chi&\chi_{\tau\tau}\\ \hline
 -1&1&-4\chi&5\chi&\chi\\
 +1&5&20\chi&5\chi&25\chi .
\end{array}
\end{equation}
Conversely, suppose $x=bz+c_0$ with $b\ne0$. For either choice of sign, set
\[
 \tau=-\frac{x}{2\gamma},\qquad
 \binom{P}{Q}=\sqrt{-\frac{a\gamma}{b}}
              \binom{e^{-x/2}}{e^{x/2}},\qquad
 \rho=\sigma e^{-x}.
\]
Direct substitution verifies \eqref{eq:Htwo} together with the identities $Q/P=g$ and
$2PQ\,\dd\tau=a\,\dd z$, so the resulting lifts realize both nondegenerate splittings
in \eqref{eq:split}.
\end{proof}

The multipliers $1$ and $25$ therefore describe acceleration in the respective
auxiliary parameters, whereas in the common coordinate the two branches satisfy the
same identity $\gamma^2\,\dd\tau^2=\dd x^2/4$.

This local characterization also admits a classical interpretation. Wherever $x'\ne0$,
the metric gives $\sqrt{-K}=|x'|/(a\cosh^2u)$ and the vertical component of the unit
normal satisfies $1-N_3^2=1/\cosh^2u$. Lee's second Chern--Ricci function in the
vertical direction \cite{Lee} consequently reduces to
$\log((1-N_3^2)/\sqrt{-K})=\log(a/|x'|)$. By holomorphicity, this function is constant
precisely when $x''=0$ on the patch. The period condition will single out the
catenoidal covers within the local catenoid--helicoid associate family.

\lead{Recovering the differential from the two terms}
The calculation that led to \eqref{eq:Dg} also reveals how the choice of lift affects
the determinant of the two derivative terms. On a patch where $x'\ne0$, take any lift,
set $D=3+\nu+\nu^{-1}$ and $J=\nu-\nu^{-1}$, and use $x$ as a local coordinate.
Combining the two rows of \eqref{eq:Htwo} with the height differential, we obtain
\[
 x_\tau=-2D,\qquad (\log(PQ))_\tau=2J,\qquad x'=-aD/(PQ).
\]
In particular, $D\ne0$, so we may take the logarithmic derivative of $x'$ with respect
to $x$. Substituting $\rho=\nu e^{-x}$ then gives
\begin{equation}\label{eq:detconnection}
 \frac{\Dg}{(x')^2}=\frac JD\left(1+\frac{\nu_x}{\nu}\right),
 \qquad
 \frac{\det\big((\Hop_2)_\tau\chi,\Hop_2^2\chi\big)}{20D^2PQ}
 =\frac JD\left(1-\frac{\nu_x}{\nu}\right).
\end{equation}
Indeed, $D_x=J\nu_x/\nu$, while the determinant itself is $10PQJ\rho_\tau/\rho$.
Although the two expressions agree wherever $\nu_x=0$, only the one on the left is
determined by the immersion in height coordinates. In the global comparison we use
$\Dg$ directly, since it remains defined at zeros of $x'$.

\lead{The same catenoid with a different lift}
To see the dependence on the lift even for a catenoid, take $g=e^z$, $a=1$ and
$\nu=2e^{-z}$ near the origin and set
\[
 \rho=\nu/g,\qquad \frac{\dd\tau}{\dd z}=-\frac1{2D},
 \qquad P^2=-D/g,\qquad Q=gP .
\]
These choices give $2PQ\,\dd\tau=\dd z$, and the identities
$(\log(PQ))_\tau=2(\nu-\nu^{-1})$ and $x_\tau=-2D$ verify both rows of
\eqref{eq:Htwo}. At the origin, however, $(\Hop_2)_\tau\chi=(88P,22Q)^{\mathsf T}$ and
$\Hop_2^2\chi=5\chi$ have determinant $330PQ$ even though $\Dg=0$. Thus the geometric
criterion concerns the \emph{existence} of an aligned lift, a question that $\Dg$
resolves without any prior choice of $\rho$.

\lead{The period and the winding number}
If $\Dg$ vanishes on an open set, holomorphic continuation makes it vanish on the
entire cylinder. On the universal cover we then have $x=bz+c_0$, and the period
relation $x(z+2\pi\ii)-x(z)=2\pi\ii k$ forces $b=k$. When $k=0$, the tangent in
\eqref{eq:horizontal} is a nonzero constant on each circle, precluding closure. When
$k\ne0$, the sections close and integration gives a catenoid covered $|k|$ times,
possibly with its waist displaced in height. Having identified this comparison family,
we turn to the dependence of its area on the position and radius of the waist and on
the number of sheets.

\subsection{Comparison at fixed vertical component of flux}\label{sec:fixed}
\begin{proposition}[Fixed vertical component of flux]\label{prop:flux}
Suppose $m=|k|\ge1$ and fix $a=F_3/(2\pi)>0$. Among immersions of absolute degree $m$
with this vertical component of flux, the $m$-fold cover of the centered catenoidal
waist of radius $a/m$ is the unique area minimizer up to the symmetries of
Theorem~\ref{th:main}. Its area is
\[
 A_{m,a}=\pi aH+\frac{\pi a^2}{m}\sinh\!\left(\frac{mH}{a}\right).
\]
More precisely, if we write $\eta=u-ks-c$, the area excess satisfies
\begin{equation}\label{eq:nonzero}
 A-A_{m,a}\ge
 \frac{\pi a^2}{m}\sinh(2mh)\big(\cosh(2c)-1\big)
 +2\pi a^2\int_{-h}^{h}\av{\eta^2}\,\dd s .
\end{equation}
\end{proposition}
\begin{proof}
By \eqref{eq:mean} the angular mean of $\eta$ vanishes. We may therefore apply the
tangent line inequality with the quadratic remainder supplied by $(\cosh^2
x)''=2\cosh(2x)\ge2$ to obtain
\[
 A=2\pi a^2\int_{-h}^h\av{\cosh^2u}\,\dd s
 \ge 2\pi a^2\int_{-h}^h\big(\cosh^2(ks+c)+\av{\eta^2}\big)\,\dd s .
\]
Integrating the mean term gives \eqref{eq:nonzero} without imposing any condition on
the horizontal flux. Since both terms on the right of \eqref{eq:nonzero} are
nonnegative, equality $A=A_{m,a}$ forces $c=0$ and, by continuity, $\eta=0$
everywhere. The Cauchy--Riemann equations now yield
\[
 u=ks,\qquad v=k\theta+\alpha,\qquad g(z)=e^{\ii\alpha}e^{kz}.
\]
Integrating $Y$ and allowing for Euclidean symmetries and the choice of orientation,
we recover the immersion
\[
 X(s,\theta)=
 \left(\frac a m\cosh(ms)\cos(m\theta),\
       \frac a m\cosh(ms)\sin(m\theta),\ as\right).
\]
This regular $m$-fold cover has vertical flux, and the product of its waist radius and
covering degree equals $a$ as required. It realizes the lower bound for every $H>0$
and $a>0$, although the comparison imposed no covering assumption on the competitors.
\end{proof}

\subsection{Area excess and the alignment defect}\label{sec:remainder}
For $m=|k|\ge1$ we call the difference $A(X)-A_{m,a}$ the \emph{area excess} at fixed
$F_3$. To relate the contribution of $\av{\eta^2}$ in \eqref{eq:nonzero} to the
alignment defect $\Dg$, let a subscript $n\ge1$ on a real function of the angular
variable denote orthogonal projection onto the span of $\cos(n\theta),\sin(n\theta)$.
In particular, put
\[
 R_n(s)=(\operatorname{Re}\Dg)_n(s,\cdot),\qquad
 I_n(s)=(\operatorname{Im}\Dg)_n(s,\cdot).
\]
The periodic holomorphic function $x-kz$ satisfies $\Dg=-\partial_\theta^2(x-kz)$.
Taking real parts and applying \eqref{eq:mean}, we find that $R_n=n^2\eta_n$, so the
second term on the right of \eqref{eq:nonzero} has the exact representation
\begin{equation}\label{eq:remainder}
 2\pi a^2\int_{-h}^h\av{\eta^2}\,\dd s
 =2\pi a^2\sum_{n\ge1}\frac{1}{n^4}
                 \int_{-h}^h\av{R_n(s)^2}\,\dd s .
\end{equation}
To justify the identity, apply Parseval's formula on interior circles and then use
monotone convergence. Vanishing of this expression implies $u=ks+c$ throughout the
cylinder and hence $\Dg=0$ by the Cauchy--Riemann equations. Conversely, if $\Dg=0$,
every summand vanishes. For $k\ne0$, Proposition~\ref{prop:alignment} therefore
characterizes the zero set of this term by the existence of locally aligned lifts.

The separate centering term in \eqref{eq:nonzero} is essential even for a catenoid.
Displacing its waist leaves the expression in \eqref{eq:remainder} equal to zero on
either aligned branch, although the displacement $c\ne0$ increases the area.

\subsection{Optimization over flux}
To optimize over the remaining scale, introduce the variable $T=2mh=mH/a$, in terms of
which
\[
 \frac{A_{m,a}}{\pi H^2}=m f(T),\qquad
 f(T)=\frac{T+\sinh T}{T^2},\qquad
 f'(T)=\frac{\sinh T}{T^3}\left(T\tanh(T/2)-2\right).
\]
Since $T\tanh(T/2)$ increases strictly from zero to infinity, the unique minimizer
$T_c$ is determined by $T_c\tanh(T_c/2)=2$. We thus obtain
\[
 \cat=\pi H^2 f(T_c),\qquad a_{\rm opt}=\frac{mH}{T_c},\qquad
 F_{3,\rm opt}=\frac{2\pi mH}{T_c}.
\]
In particular, the optimal radius $H/T_c$ is independent of the number of sheets. At
an arbitrary flux the difference from the absolute minimum includes the additional
nonnegative term $\pi H^2m[f(T)-f(T_c)]$ beyond those in \eqref{eq:nonzero}. This
proves Theorem~\ref{th:main} for $k\ne0$.

We can now distinguish the roles of the multipliers in \eqref{eq:split} and of the
winding magnitude $m$. Either aligned branch can lift the minimizing cover for any
$m\ge1$, while the factor $m$ in its area simply counts traversals of the waist.

\section{Conformal width and symmetry in degree zero}\label{sec:reduce}
At $k=0$, vanishing of the defect $\Dg$ would force $x$ to be constant by periodicity.
The resulting horizontal tangent in \eqref{eq:horizontal} would be constant and
nonzero, contradicting the closure condition $\av{\cosh u\,e^{\ii v}}=0$. While this
rules out equality in the angular convexity estimate, it leaves open the possibility
of a sequence approaching equality. To obtain a uniform gap we must control the
conformal width as well as the nonconstant part of the tangent angle.

Since the construction below produces a closed example with $F<2.54$, it suffices to
consider competitors with $F\le 2.54$. The exclusions in this section apply to every
competitor and require no prior existence theorem.

\begin{lemma}[Width exclusion]\label{lem:width}
Every degree-zero competitor with $F\le2.54$ has conformal half-width in the interval
$.51<h<.865$.
\end{lemma}
\begin{proof}
Since a simple closed regular plane curve has turning number $\pm1$, the middle
section must have a point of multiplicity at least two. Set $V=X_\theta(0,\theta)/a$,
$S=\av{|V|^2}\ge1$ and $D=\av{|V_\theta|^2}$. After scaling by $1/a$, this section has
length at most $2\pi\sqrt S$ and speed at least one, while its normalized bending
energy is at least $4\varpi^*$ by \cite[Theorem~1.1]{Miura}. The identity
$|V_\theta|^2=(|V|_\theta)^2+|V|^4|\kappa|^2$ then yields $D\ge b/\sqrt S$ with
$b=2.848<\varpi^*/\pi^2$. Indeed, writing $\rho=|V|$, we obtain $2\pi
D\ge\int\rho^4|\kappa|^2\,\dd\theta \ge\int|\kappa|^2\,\dd\ell$, where
$\dd\ell=\rho\,\dd\theta$.

To translate this bending estimate into a restriction on the width, put $T=2h$,
$P=T+\sinh T$ and $Q=(\sinh(2T)/2-\sinh T)/3$. In the harmonic continuation of each
mode of $V$, the even part in $s$ contributes $(T+\sinh(nT)/n)\av{|V_n|^2}$ to $T^2
F$, while the contribution of the odd part is nonnegative. By the positive Taylor
series, the excess of the modal weight over $P$ is at least $(n^2-1)Q$. It follows
that $T^2 F\ge PS+q(D-S)$ whenever $0\le q\le Q$, since $D\ge S$.

To justify the modal comparison, recall that $V_n$ denotes the projection onto
frequency $n$, including both sine and cosine components, and that closure eliminates
the constant mode. The even extension is $V_n\cosh(ns)$, whose contribution follows by
integrating $2\cosh^2(ns)$ over $[-h,h]$. For $n\ge2$ the quotient
$(n^{2j}-1)/(n^2-1)$ is nondecreasing in $n$ for every $j\ge1$, so comparison with
frequency two holds coefficient by coefficient.

We combine this estimate with the tangent bound $D\ge u_0-v_0 S$ at $S=r^2$, where
$u_0=3b/(2r)$ and $v_0=b/(2r^3)$, choosing $q=\min(Q,P/(1+v_0))$. Since
$P-(1+v_0)q\ge0$ and $S\ge1$, the tangent bound gives
\[
 T^2F\ge (P-(1+v_0)q)S+qu_0\ge P+(u_0-v_0-1)q .
\]
For $T\le1.02$ take $r=1$. In this range $q=Q$, because the positive series for $Q/T$
makes it increasing, $(1+v_0)Q(1.02)/1.02<2$ and $P/T\ge2$. For $T\ge1.73$ take
$r=1.1$. The first branch $(P+(u_0-v_0-1)Q)/T^2$ is convex, as is evident on
separating the term $2/T$ from the remaining positive power series. At the two
respective endpoints its value exceeds $2.54$, with negative derivative at the left
endpoint and positive derivative at the right. On the right the alternative branch
also has the lower bound $u_0 f_c/(1+v_0)>2.54$. Consequently $F\le2.54$ is possible
only when $.51<h<.865$. The respective endpoint lower bounds are $2.54474$ and
$2.54416$, and Appendix~\ref{app:arith} gives the enclosure of $\varpi^*$ together
with the endpoint tests.
\end{proof}

\subsection{The middle angle}
Since the Gauss map $g$ has degree zero, it admits a single-valued logarithm $u+\ii
v$. Put $w=u(0,\cdot)$ and $\phi=v(0,\cdot)$. By rotating the surface we can arrange
that $\av\phi=0$, after which a translation of $\theta$ puts the fundamental harmonic
in the form $B\sin\theta$ with $B\ge0$. Closure of the middle section then requires
\[
 C=\av{\cosh w\cos\phi}=0 .
\]
This real component of the period condition suffices for the lower bound. To express
the cost of each angular mode, define
\[
 d_n(h)=\frac{\sinh(2nh)}{2nh}-1,\qquad v_n=\sqrt{d_n},\qquad p_n=1/v_n .
\]
Decompose $u=u_e+u_o$ into its even and odd parts with respect to $s$. By the
Cauchy--Riemann equations a mode $b\sin(n\theta)+c\cos(n\theta)$ of $\phi$ contributes
$(b\cos(n\theta)-c\sin(n\theta))\sinh(ns)$ to $u_o$, while the even part is the
harmonic extension of $w$ with vanishing normal derivative at the middle circle. We
denote the projection of $\phi$ onto the $n$th angular frequency by $\phi_n$.

The reason for using the middle angle becomes apparent from \sect{sec:remainder}. On
the middle circle we have $R_n(0)=n^2 w_n$ and $I_n(0)=n^2\phi_n$, so the angle
records the imaginary part of the same differential whose real part appears in
\eqref{eq:remainder}. The period condition $C=0$ imposes a first restriction on these
coefficients,
\begin{equation}\label{eq:phasecost}
 1=\av{1-\cos\phi}-\av{(\cosh w-1)\cos\phi}
 \le \frac12\sum_{n\ge1}\frac{\av{I_n(0)^2}}{n^4}
            +\av{\cosh w-1}.
\end{equation}
Here we have used $\av\phi=0$, Parseval's identity and the elementary inequality
$1-\cos y\le y^2/2$. The two terms on the right can be estimated separately by
decomposing the energy according to parity in height.

\subsection{The cost of the even part}
Averaging the integrand $\cosh(2u)$ at opposite heights gives
$\cosh(2u_e)\cosh(2u_o)$. Harmonicity and integration by parts show that the angular
average of $\cosh(2u_e)$ is an even convex function of $s$ and therefore takes its
minimum at the middle level. It follows that
\[
 E\ge E_o+\av{\cosh(2w)-1}\ge E_o+4\av{\cosh w-1},\qquad
 E_o=\int_0^1\av{\cosh(2u_o(ht,\theta))}\ddt .
\]
The inequality $\cosh(2x)\ge1+2x^2$ implies $E_o\ge1+\sum d_n\av{\phi_n^2}$. Combining
this with \eqref{eq:phasecost} and the identity $\av{\phi_1^2}=B^2/2$ yields, for
$B\le1.5$,
\[
 E-1\ge d_1 B^2/2+\min(4,2d_2)(1-B^2/4).
\]
Because $d_1<\min(2,d_2)$, the right-hand side attains its minimum over $B\in[0,1.5]$
at $1.5$. At the other extreme, $B\ge3$ implies $E-1\ge9d_1/2$. The calculation in
\texttt{support()} verifies that both lower bounds exceed $5.08h-2$ throughout the
admissible width interval, leaving only $1.5<B<3$. In particular, every degree-zero
competitor with $F\le2.54$ satisfies $\av{I_1(0)^2}=B^2/2>9/8$, so the first harmonic
alone bounds the mean square of the alignment defect on the middle circle away from
zero.

\begin{lemma}[Symmetry estimate]\label{lem:symmetry}
Let $\psi$ be the projection of $\phi$ onto the odd sine modes and set
$\chi=\phi-\psi$. Then for every $0<\lambda<\min(4,2d_2)$,
\[
 E+\lambda C\ge E_o(\psi)+\lambda\av{\cos\psi}
 +(4-\lambda)\av{\cosh w-1}+(d_2-\lambda/2)\av{\chi^2}.
\]
Here $E_o(\psi)$ denotes the energy of the odd extension in height determined by the
projected angle alone.
\end{lemma}
\begin{proof}
The contribution to $C$ involving $\cosh w-1$ is bounded below by $-\av{\cosh w-1}$.
To estimate the remaining terms, vary $\psi$ in the direction $\chi$. The first
variation of the mean cosine vanishes by orthogonality, since $\sin\psi$ contains only
odd sine modes. For the same reason the first variation of $E_o$ at $\psi$ vanishes in
the direction $\chi$, as $\sinh(2u_o(\psi))$ contains only odd cosine modes.

The second derivatives of $\cosh(2x)$ and $\cos x$ are bounded below by $4$ and $-1$,
respectively. We may integrate the resulting Taylor inequalities first over interior
subcylinders and then pass to the limit, since the projection is an average of signed
reflections and convexity ensures that its energy is finite. In particular, the
quadratic remainder in $E_o$ contributes at least $\sum_{n\ge2} d_n\av{\chi_n^2}\ge
d_2\av{\chi^2}$ because the projection retains the entire fundamental harmonic.
\end{proof}

Although the original competitor satisfies $C=0$, its projection need not do so. We
therefore keep the multiplier term on the right throughout the comparison. If both
positive remainders vanish, then $w=0$ and $\chi=0$, in which case the middle curve
has constant speed and the real part of the logarithm is odd in height.

\section{A global quadratic estimate}\label{sec:quadratic}
\subsection{Stationary equations}\label{sec:stat}
For the symmetric problem we take $b_1=B$ and normalize the higher amplitudes by
setting $Y_n=v_n b_n$ for odd $n\ge3$. A subscript $+$ will refer to this set of
indices. In the coordinates $(h,B,Y)$, with $t$ ranging over $[0,1]$, the profiles and
functionals become
\begin{align*}
 P_n(t,h)&=\sinh(nht)/v_n(h),\qquad \int_0^1P_n^2\ddt=1/2,\\
 U&=B\sinh(ht)\cos\theta+\sumn Y_nP_n(t,h)\cos(n\theta),\\
 \psi&=B\sin\theta+\sumn p_n(h)Y_n\sin(n\theta),\\
 E&=\int_0^1\av{\cosh(2U)}\ddt,\qquad C=\av{\cos\psi},\qquad F=(1+E)/(2h).
\end{align*}
From now on $E,C$ denote the symmetric functionals. Since a series of odd sine modes
automatically satisfies the imaginary part of the closure condition, the stationary
equations for $h,B,Y$ involve a single real multiplier $\lambda$ and take the form
\begin{equation}
 C=0,\qquad \nabla_{B,Y}(E+\lambda C)=0,\qquad
 \partial_h(E+\lambda C)=2F . \label{eq:stat}
\end{equation}
In differentiating with respect to $h$ we hold $B,Y,\lambda$ fixed. For a finite
series we restrict the gradient to the retained modes, while in infinite dimension the
equations in $Y$ express stationarity against each individual Fourier mode. We
differentiate only at profiles having the regularity established below.

The normalization makes the quadratic part of the tail independent of $h$. In the
language of \eqref{eq:phasecost}, the projected angle consists precisely of the odd
sine components of $\operatorname{Im}\Dg(0,\cdot)$ divided by $n^2$. To obtain the
sharp constant we must optimize these components subject to the period condition
$C=0$.

\subsection{Reference quantities}
A subscript $0$ will distinguish a reference profile, which may be an exact stationary
point or an approximation with a small residual. For this profile define
$S_n(t)=2\av{\sinh(2U_0)\cos(n\theta)}$, $j_n=\av{\sin\psi_0\sin(n\theta)}$ and
\[
 G(h)=\int_0^1S_1(t)\sinh(ht)\ddt,\qquad
 g_n(h)=\int_0^1 S_n(t)P_n(t,h)\ddt,\quad n\ge3 .
\]
At the reference, the derivatives of $E+\lambda_0C$ with respect to the fundamental
and higher amplitudes are $G(h_0)-\lambda_0j_1$ and $g_n(h_0)-\lambda_0 j_n p_n(h_0)$,
respectively. We denote these residuals by $e_1,e_+$ and the corresponding width
residual by $e_h=\partial_h(E+\lambda_0 C)_0-2F_0$.

In this section the notation $g(h)=(g_n(h))_{n\ge3,\ n\ \mathrm{odd}}$ refers to the
vector of integrals just defined. We retain the notation $g(z)$ for the Gauss map.
\subsection{Bounds on the reference profile}\label{sec:bounds}
Unless otherwise specified, we use the unweighted $\ell^2$ norm for sequences and sum
over odd indices $n\ge3$ in expressions involving the higher modes. Our comparison
requires the following bounds on the reference profile,
\begin{align*}
 .60499213&\le h_0\le.60499216,&2.33467&\le\lambda_0\le2.33469,\\
 2.41970&\le B_0\le2.41972,&.50875&\le j_1\le.50877,\\
 |Y_{03}|&<.079,\quad \|Y_{0+}\|<.083,&\|Y_{0,\ge5}\|&<.024,\quad \sum_{n\ge3}|b_{0n}|<.043,\\
 |j_3|&<.203,\quad \|j_{\ge5}\|<.009,&g_3(h_0)&>.230,\quad
 \sum_{n\ge3}\int_0^1 S_n^2\ddt<.38^2.
\end{align*}
together with $\|S_1\|_{L^2(0,1)}<4$ and the condition that the moments $\int_0^1 t^k
S_1(t)\ddt$ for $k=1,3,5,7$ lie, in the indicated order, in the intervals
\[
 [1.8856,1.8857],\quad[1.2554,1.2556],\quad[.9495,.9498],\quad[.7659,.7663].
\]
We shall verify these enclosures first for a trigonometric polynomial and then show
that they persist at the exact stationary point obtained from it.

\subsection{Statement of the estimate}
To compare a competitor with the reference, write $r=h-h_0$, $\delta=B-B_0$, $Z=Y-Y_0$
and $z=\|Z\|$, using the last symbol locally in place of the complex coordinate.
Choose the multiplier according to the width of the competitor by setting
\[
 \lambda=\lambda_0+\sigma r,\qquad
 \sigma=\begin{cases}6.63&.51\le h<.55,\\6.4&.55\le h\le.865.\end{cases}
\]
The endpoint estimates in \sect{sec:squares} ensure that $0<\lambda<\min(4,2d_2)$
throughout the interval. Denote by $p,p_0$ the diagonal operators with entries
$p_n(h),p_n(h_0)$ on the higher modes, and set $\xi=pY-p_0Y_0$. When applying
Lemma~\ref{lem:symmetry} we distinguish the original functionals $F,C$ from their
symmetric counterparts. For a general competitor the coordinates $Y$ refer to its
projected angle and are square summable by the quadratic lower bound for $E_o$.

\begin{proposition}[Global comparison]\label{prop:global}
Suppose that the reference satisfies the bounds in \sect{sec:bounds} and the
summability condition $\sum_{n\ge3,\ n\ {\rm odd}} n^6|Y_{0n}|^2<\infty$, as do both
the polynomial and the limit constructed below. Near the reference width the profile
series and their width derivatives converge uniformly by Cauchy--Schwarz, since
$P_n=O(\sqrt n)$, $\partial_h P_n=O(n^{3/2})$ and $\sum n^{-3}<\infty$, with the first
two estimates following from \sect{sec:deriv}. The same formulas give the
corresponding bounds for $p_n$.

Set $D_0=(r^2+\delta^2+z^2)^{1/2}$ and $\epsilon=\|(e_h,e_1,e_+)\|$. Then every
symmetric profile of finite energy with $.51\le h\le.865$ and $1.5\le B\le3$ satisfies
\begin{equation}\label{eq:support}
 \begin{aligned}
  2h(F-F_0)+\lambda(C-C_0)
    &\ge .36r^2+.005(\delta^2+z^2)-\epsilon D_0\\
    &\ge .005D_0^2-\epsilon D_0 .
 \end{aligned}
\end{equation}
For a general competitor the following additional terms enter both lower bounds,
\[
 (4-\lambda)\av{\cosh w-1}+(d_2-\lambda/2)\av{\chi^2}.
\]
\end{proposition}
For the attainment argument in \sect{sec:attain} it will suffice to retain the weaker
estimate $.001D_0^2-\epsilon D_0$ together with the two symmetry terms. We prove the
stronger assertion by first controlling the dependence of the profiles on width and
then separating the fundamental amplitude from the higher modes in the period
constraint. Completing two squares will give the required uniform bound.

\subsection{Width derivatives}\label{sec:deriv}
Throughout this subsection primes denote differentiation with respect to $h$. Our aim
is to establish, uniformly for $.51\le h\le.865$, the estimates
\begin{equation}
 \|P_n'\|_{L^2}\le\frac{1}{2\sqrt2 h}<.70,\qquad
 \|P_n''\|_{L^2}\le1.8/h^2. \label{eq:deriv}
\end{equation}
Set $x=nh$ and $y=xt$, and equip the variable $t$ with the probability density
$2P_n^2$. Write $a=y\coth y$, $m=\mathbb E a$ and $f=y^2/\sinh^2y$. The variable
$D=x-y$ has density proportional to $\sinh^2(x-D)$ on $[0,x]$. Its logarithmic
derivative is at most $-2$, which gives the tail bound $\Pr(D>s)\le e^{-2s}$.

Log concavity also implies that the ratio of the densities at $D+s$ and $D$ decreases
with $D$. The conditional mean of this ratio above a threshold $t$ is
$\Pr(D>s+t)/\Pr(D>t)$ whenever $\Pr(D>t)>0$. As the ratio is decreasing, this
conditional mean cannot exceed its unconditional mean $\Pr(D>s)$. We conclude that
\[
 \Pr(D>s+t)\le\Pr(D>s)\Pr(D>t).
\]
Integration in both variables gives $\mathbb E D^2/2\le(\mathbb E D)^2$ and hence, by
the exponential tail bound, $\operatorname{Var}D\le1/4$. Since $a$ is increasing with
derivative at most one, the independent-copy formula for variance yields
$\operatorname{Var}a\le1/4$. The same Lipschitz bound gives $|a-m|\le\max(D,1/2)$,
from which we obtain $\mathbb E(a-m)^4\le 4!/2^4+1/16$.

Combining the identity $h m'=m-\mathbb E f+2\operatorname{Var}a$ with logarithmic
differentiation, we find
\[
 hP_n'=(a-m)P_n,\qquad
 h^2P_n''=\big((a-m)^2-2\operatorname{Var}a-f+\mathbb E f\big)P_n .
\]
Substituting $0\le f\le1$ and the preceding moment bounds establishes
\eqref{eq:deriv}, since $(1.25+.50+.5)/\sqrt2<1.8$. For the normalizing factors we
likewise have $hv_n'/v_n=m$ and $h^2 v_n''/v_n=\mathbb E y^2+\operatorname{Var}a$,
from which it follows that $|p_n'|\le(n+1/h)p_n$ and $|p_n''|\le4(n+1/h)^2p_n$. In
particular, for $n\ge5$,
\[
 p_n<.26,\qquad |p_n'|<1.9,\qquad |p_n''|<51 .
\]
To verify the numerical bounds, write
$p_n=\sqrt{4x}\,e^{-x}(1-e^{-4x}-4xe^{-2x})^{-1/2}$. On the interval $x\ge2.55$ the
denominator is increasing and $x^{5/2}e^{-x}$ is decreasing. All three expressions can
therefore be bounded by evaluation at $x=2.55$ and $h=.51$ after substituting
$n+1/h=(x+1)/h$.
\subsection{Separation of the angular variables}\label{sec:remainders}
The period estimate requires different quadratic bounds in the fundamental direction
and in the remaining directions. With $\alpha=.03$ and $\beta=.52$, we claim that
\begin{equation}\label{eq:angular}
 C-C_0\ge -j_1\delta-j_+\cdot\xi-\alpha\delta^2-\beta\|\xi\|^2
\end{equation}
for the projected problem, where $\|\xi\|$ denotes the sequence norm and
$\|\cdot\|_{L^2}$ uses normalized angular measure.

Put $s=\sin\theta$. To see that $-\av{s^2\cos(B_0s)}$ exceeds $.220$, expand the
cosine through degree $16$ with absolute error at most $2.41972^{18}/18!$ and use the
exact moments $\av{s^{2i}}=4^{-i}\binom{2i}{i}$. Restoring the reference tail changes
the result by at most $.043/2$, while the third derivative with respect to the
fundamental amplitude is bounded in absolute value by $\av{|s|^3}=4/(3\pi)<.425$.
Taylor's formula for variation of $B$ alone therefore gives a quadratic coefficient of
at least
\[
 (.220-.043/2)/2-.425(.92)/6>.032 .
\]
Varying the higher amplitudes by $\xi$ introduces a pure quadratic error of at most
$\|\xi\|^2/4$, since the corresponding angular $L^2$ norm is $\|\xi\|/\sqrt2$.

To estimate the mixed term at an intermediate amplitude $u$, subtract $s\cos(um)$ from
$s\cos(us)$, where $m=\av{|s|^3}/\av{s^2}$. The term subtracted is orthogonal to the
higher modes, and the evenness and Lipschitz continuity of the cosine give
\[
 \|s(\cos(us)-\cos(um))\|_{L^2}
 \le u\sqrt{3/8-2(4/(3\pi))^2}.
\]
Restoring the reference tail increases this norm by at most $.043/\sqrt2$. Since the
mean of $u$ along the segment is $(B+B_0)/2<2.711$, the mixed term is bounded in
absolute value by $.255|\delta|\|\xi\|$, as follows from
\[
 \frac{2.711}{\sqrt2}\sqrt{3/8-2(4/(3\pi))^2}+.043/2<.255 .
\]
The available quadratic terms absorb this mixed contribution because
$.255^2<4(.032+\alpha)(\beta-1/4)$, proving \eqref{eq:angular}.

\subsection{A supporting field and two squares}\label{sec:squares}
For the first and second divided differences write $f[1]=(f(h)-f(h_0))/r$ and
$f[2]=(f[1]-f'(h_0))/r$, using their continuous extensions at $r=0$. For each
competitor we fix the slope $\sigma$ at its width and use the same affine function
$\mu(x)=\lambda_0+\sigma(x-h_0)$ throughout the calculation. In particular
$\mu(h)=\lambda$, and even when the interval between the two widths contains $.55$ we
form all differences using this one affine extension. Let $q_n(x)=\mu(x)p_n(x)$.

Taking the supporting line to the convex function $\cosh(2u)-2u^2$ at $U_0$ gives the
pointwise lower bound
\[
 \cosh(2U)-\cosh(2U_0)
 \ge 2\sinh(2U_0)(U-U_0)+2(U-U_0)^2 .
\]
To isolate the contribution of the fundamental mode, set
\[
 R(t)=S_1(t)-2B_0\sinh(h_0t),\quad
 W(x)=\int_0^1R(t)\sinh(xt)\ddt,\quad
 A(x,b)=\tfrac12 d_1(x)b^2+W(x)b .
\]
Since $\int_0^1\sinh^2(xt)\ddt=d_1(x)/2$, the fundamental mode contributes
$A(h,B)-A(h_0,B_0)$ after integration. The linear contribution of the higher modes is
$g(h)\cdot Y-g(h_0)\cdot Y_0$, and their quadratic remainder satisfies
\[
 \tfrac12z^2+\sumn Y_nY_{0n}\|P_n(\cdot,h)-P_n(\cdot,h_0)\|_{L^2(0,1)}^2
 \ \ge\ \tfrac12z^2-.012|r|z.
\]
For the last step we used $Y_nY_{0n}\ge-|Z_nY_{0n}|$ together with
$.70^2(.083)(.261)<.012$. Orthogonality, \eqref{eq:deriv} and Cauchy--Schwarz justify
the summation, since finite energy makes $U$ square integrable and the supporting
field is square integrable by \sect{sec:bounds}.

To collect the terms according to their degree in the increments, put
\begin{align*}
 D&=d_1(h)-2\alpha\lambda,\qquad
 M=B_0 d_1[1]+W[1]-\sigma j_1,\qquad
 T=\tfrac12 B_0^2 d_1[2]+B_0W[2],\\
 V&=g[1]-j_+ q[1],\qquad
 N=(g[2]-j_+ q[2])\cdot Y_0 ,
\end{align*}
where $q$ acts diagonally and products of sequences are taken componentwise. The
squared profile difference has vanishing first derivative at the reference, so
$A_b(h_0,B_0)=G(h_0)$ and $A_x(h_0,B_0)=B_0G'(h_0)$. Expanding the fundamental
contribution exactly gives
\begin{align*}
 A(h,B)-A(h_0,B_0)
  &=B_0G'(h_0)r+G(h_0)\delta+\tfrac12 d_1(h)\delta^2\\
  &\quad +(M+\sigma j_1)r\delta+Tr^2 .
\end{align*}
The linear period term $-\lambda j_1\delta$ cancels the mixed contribution $\sigma
j_1r\delta$, leaving $e_1\delta$ at first order in the amplitude. The corresponding
cancellation for the higher modes follows from the identity
\[
 \lambda\xi=q(h)Z+\big(q(h)-q(h_0)-\sigma r p_0\big)Y_0 .
\]
Indeed, $q'(h_0)-\sigma p_0=\lambda_0p'(h_0)$, so the choice of slope contributes no
linear term in $r$. Using $2h(F-F_0)=E-E_0-2F_0r$, we recover $e_hr+e_1\delta+e_+\cdot
Z$ as the full first variation. Subtracting it from the comparison yields
\begin{align}
 &2h(F-F_0)+\lambda(C-C_0)-e_hr-e_1\delta-e_+\cdot Z \notag\\
 &\quad\ge \tfrac12D\delta^2+Mr\delta+Tr^2
     +\tfrac12 z^2+r V\cdot Z+Nr^2-.012|r|z-\beta\lambda\|\xi\|^2 .
 \label{eq:twosquares}
\end{align}
Keeping the difference of the two periods in this calculation allows us to use a
reference profile that need not itself close.

\lead{The first square}
For $i=1,3,5,7$ the respective moments $\rho_i=\int_0^1t^iR(t)\ddt$ lie in the
intervals
\[
 [.873,.874],\quad[.643,.645],\quad[.510,.512],\quad[.423,.425].
\]
These enclosures follow by subtracting $2B_0\sum_{k\ge1,\ k\ {\rm odd}}
h_0^k/(k!(i+k+1))$ from the moments in \sect{sec:bounds}. Truncation at $k=11$ leaves
a tail smaller than $2/13!$ before multiplication, and we also have
$\|R\|_1\le4+B_0\sqrt{2d_1(h_0)}<8$. Retaining in $W$ the four terms $\rho_i x^i/i!$,
we bound the first and second divided differences of the remainder by
$8\sum_{j\ge8}1/j!$ and $4\sum_{j\ge7}1/j!$, respectively, by differentiation on
$[0,1]$. The first two terms of $d_1$ and the cubic term of $W$ already give
\[
 T\ge \frac{B_0^2}{2}\left(\frac23+
 \frac2{15}(h^2+2hh_0+3h_0^2)\right)
 +B_0\left(\frac{.643}{6}(h+2h_0)-.001\right)>3.16 .
\]

To estimate $M$, truncate $d_1(x)=\sum_{i\ge2,\ i\ {\rm even}}(2x)^i/(i+1)!$ at degree
ten. The resulting total error in $M$ is less than
$8\sum_{j\ge8}1/j!+2B_0(12)2^{12}/13!<.001$. The retained first differences increase
in each argument, as one sees from the expression $\sum_{k=0}^{i-1}h^kh_0^{i-1-k}$ for
the first difference of a monomial of degree $i$. Since $d_1'(.51)>.06(6.63)$, the
coefficient $D$ is also increasing on each affine branch. Evaluating at the endpoints,
with each slope used on the closure of its own interval, gives the following bounds.
\[
\begin{array}{@{}lcccc@{}}
 \toprule
 h&\sigma&D\text{ exceeds}& |M|\text{ is below}&
 \dfrac{M^2}{2(D-.01)}\text{ is below}\\ \midrule
 {[.51,.55]}&6.63&.080&.37&.977858\\
 {[.55,.70]}&6.4 &.095&.26&.397648\\
 {[.70,.80]}&6.4 &.183&.55&.874278\\
 {[.80,.865]}&6.4&.269&.76&1.115058\\
 \bottomrule
\end{array}
\]
In every row $D>.01$ and $M^2/(2(D-.01))<1.12$, so completing the square in $\delta$
yields
\[
 \tfrac12D\delta^2+Mr\delta
 \ge .005\delta^2-\frac{M^2r^2}{2(D-.01)}
 \ge .005\delta^2-1.12r^2 .
\]

\lead{The second square}
For the higher modes the estimates needed to complete the second square are
\[
 \lambda p_3(h)^2<.70,\quad \lambda p_3(h)<1.68,\quad
 |p_3[1]|<1.55,\quad |q_3[1]|<1.2,\quad |q_3[2]|<16.4 .
\]
On each branch it suffices to test $2d_2-\mu$ and $.70d_3-\mu$ at the left endpoint,
because $2d_2'(.51)$ and $.70d_3'(.51)$ both exceed $6.63$ and the corresponding
derivatives are increasing. The endpoint bounds yield $0<\lambda<4$,
$2d_2-\lambda>.00127$, $4-\lambda>.00125$ and $\lambda p_3^2<.70$, whence $\lambda
p_3<\sqrt{4(.70)}<1.68$.

To control the divided differences of $p_3$, return to the notation of
\sect{sec:deriv}. Direct differentiation gives
\[
 h^2 p_3''/p_3=2m^2-\mathbb E y^2-\operatorname{Var}a
 \ge m^2-2\operatorname{Var}a>0 ,
\]
where $a=y\coth y\ge\max(1,y)$. Combining $m/h\le3\coth(3h)<3.30$ with $p_3<.636$, we
obtain $0\le p_3[2]<7$. Convexity ensures that the first divided difference increases
with its free argument, so the enclosure $p_3(h_0)\in[.4884,.4885]$ gives the
following endpoint bounds.
\[
\begin{array}{@{}lcc@{}}
 \toprule
 h&p_3(h)&-p_3[1]\\ \midrule
 .51 &[.6353,.6354]&[1.54,1.55]\\
 .55 &[.5677,.5678]&[1.43,1.45]\\
 .70 &[.3796,.3797]&[1.14,1.15]\\
 .865&[.2477,.2478]&[.92,.93]\\
 \bottomrule
\end{array}
\]
On each of the three intervening intervals, the monotonicity of $p_3$ and $p_3[1]$
allows us to bound $q_3[1]=\lambda_0p_3[1]+\sigma p_3(h)$ from the table. This proves
the claimed first-difference estimate. For the second difference the two terms in
$q_3[2]=\lambda_0p_3[2]+\sigma p_3[1]$ have opposite signs, and each has magnitude
less than $16.4$.

We deduce that $\|\xi\|\le p_3(h)z+.131|r|$, since
$(.079\cdot1.55)^2+(.024\cdot1.9)^2<.131^2$. Applying \eqref{eq:deriv} together with
the bounds in \sect{sec:bounds}, we obtain
\begin{align*}
 \|V\|+.012
 &\le .38(.70)+.203(1.2)+.057+.012<.579,\\
 |N|&\le\frac{.083(.38)(1.8)}{2(.51)^2}+.0162(16.4)+.019<.394.
\end{align*}
Indeed, the terms involving $j_n$ for $n\ge5$ contribute at most
$.009(2.335\cdot1.9+6.63\cdot.26)<.057$ and
$.024(.009)(2.335\cdot51/2+6.63\cdot1.9)<.019$ to the two estimates, respectively. The
bounds $\|g[1]\|\le .38(.70)$ and $\|g[2]\|\le .38(1.8)/(2(.51)^2)$ continue to hold
in the full sequence space by Cauchy--Schwarz and square summability of the $S_n$.

Substituting these estimates into \eqref{eq:twosquares} bounds the combined
contribution of the higher modes from below by
\[
 \tfrac12\big(1-2\beta(.70)\big)z^2
 -\big(.579+2\beta(1.68)(.131)\big)|r|z
 -\big(.394+4\beta(.131)^2\big)r^2 .
\]
We retain $.005z^2$ in the lower bound and complete the square in $z$ using the
remaining coefficient of $z^2$, which is $.262/2$. The resulting loss in the
coefficient of $r^2$ is at most
\[
 .394+4\beta(.131)^2+
 \frac{(.579+2\beta(1.68)(.131))^2}{2(1-2\beta(.70)-.01)}<1.675259<1.68 .
\]
\par\Needspace{6\baselineskip}
\lead{Conclusion}Combining the two completed squares, we find that the right-hand side of
\eqref{eq:twosquares} is bounded below by
\[
 (3.16-1.12-1.68)r^2+.005(\delta^2+z^2)
 =.36r^2+.005(\delta^2+z^2).
\]
Restoring the linear terms, whose sum is at least $-\epsilon D_0$ by Cauchy--Schwarz,
proves \eqref{eq:support} for the projected data. Lemma~\ref{lem:symmetry} supplies
both additional remainders for a general competitor and completes the proof of
Proposition~\ref{prop:global}.\hfill$\square$

\section{A polynomial reference and its residual}\label{sec:polynomial}

To apply Proposition~\ref{prop:global} before we have constructed an exact stationary
point, we need a reference with a sufficiently small residual. The freedom to use a
polynomial that closes only approximately is important here, since it allows us to
specify the entire reference by a finite list of rational numbers.

The file \texttt{sharp\_coefficients.txt} contains 180 exact decimals, of which the
first two specify $\hat h,\hat\lambda$ and the remaining 178 specify $c_n=e^{n\hat
h}\hat b_n$ for odd $1\le n\le355$. All other coefficients vanish. We distinguish the
resulting reference by hats. The proof depends only on the supplied values and the
bounds verified by \texttt{polynomial()} in integer interval arithmetic, independently
of the numerical iteration used to find them.

For the polynomial calculation let $r=e^{-\hat h}$ and $t=r^2$. In the variable
$\zeta=e^{z-\hat h}$ adapted to the outer boundary, define the Laurent coefficients by
\[
 \exp\left(\sum_{n\ {\rm odd}}\frac{c_n}{2}(\zeta^n-t^n\zeta^{-n})\right)
     =\sum_{j\in\mathbb Z} A_j\zeta^j.
\]
The symmetry of the exponent gives $A_{-j}=(-t)^jA_j$ for $j>0$. Expanding the
exponential of its positive powers first, we obtain the recursion $a_0=1$, $i
a_i=\sum_{1\le n\le i,\ n\ \mathrm{odd}}nc_n a_{i-n}/2$. Multiplication by the
exponential of the negative powers then gives $A_j=\sum_{k\ge0}a_{j+k}a_k(-t)^k$ for
$j\ge0$. With weights $w_j=(1-t^{2j})/(2j\hat h)$ and weighted coefficients $W_j=w_j
A_j$ for $j>0$, Parseval's formula yields
\[
 \hat C=A_0,\quad j_n=r^n A_n,\quad
 \hat E=A_0^2+\sum_{j\ge1} W_j A_j .
\]
Here we have used the half-period symmetry to identify $\av{|g|^2}=\av{\cosh(2U)}$. To
differentiate these formulas we must distinguish two choices of independent variables.
Let $L_n$ denote the derivative with respect to $c_n$ of $E+\hat\lambda C$ at fixed
width, and define
\[
 L_h=\hat h\left(
   \left.\partial_h(E+\hat\lambda C)\right|_{b\ {\rm fixed}}-2\hat F
 \right)
\]
at the reference. Holding the middle coefficients $b_n$ fixed leaves $C$ unchanged.
Lemma~\ref{lem:reference} converts the resulting derivative to the one at fixed $B,Y$
required in \eqref{eq:stat}. In the present variables the residuals are
\begin{align*}
 L_n&=\sum_{j\ge1}W_j(A_{j-n}-t^nA_{j+n})-(\hat\lambda+2A_0)t^n A_n,\\
 L_h&=\sum_{j\ge1}A_j^2(1+t^{2j}-2w_j)-1-A_0^2 .
\end{align*}
For the coefficient derivatives we use $\partial_{c_n} A_j=(A_{j-n}-t^nA_{j+n})/2$. To
verify the width formula, note that the endpoint value of the energy integrand, less
$1+2\hat E$, gives $L_h$. Indeed, setting $M(s)=\av{\cosh(2u(s,\cdot))}$ and keeping
the middle data fixed, we have $\hat E=\hat h^{-1}\int_0^{\hat h}M(s)\,\dd s$, from
which differentiation gives $\hat h(\partial_h E-2\hat F)=M(\hat h)-1-2\hat E$.

\subsection{Computing the moments}
Half-period symmetry implies that the coefficient of $\cos\theta$ in $\sinh(2U)$
coincides with the corresponding coefficient in $\exp(2U)$. At normalized height
$y\in[0,1]$ this gives
\[
 S_1(y)=2\sum_{j\ge0} A_j A_{j+1}
 \left(e^{-(2j+1)\hat h(1-y)}-e^{-(2j+1)\hat h(1+y)}\right).
\]
The moments follow by integrating against $y^k$ by parts. To bound $\sum_{n\ge3}\int
S_n^2$, use the identity $2\int\av{\sinh^2(2U)}=\int\av{\cosh(4U)}-1$ and evaluate the
last integral by the preceding Parseval formula with the convolution $A*A$ in place of
the original sequence. Subtracting the squared norm of the projection of $S_1$ onto
the span of $y,y^3,y^5$, computed with the Gram matrix $1/(2i+2j+3)$ for $0\le
i,j\le2$, gives an upper bound smaller than $.371^2$.

\subsection{Truncation estimates}\label{sec:cutoff}
On two-sided sequences we use the weighted norm $|A|_\alpha=\sum_j |A_j| e^{\alpha
|j|}$, which is submultiplicative under convolution. The program verifies that the
exponent defining $A$ has norm less than $6$ at $\alpha=.15$, whence $|A|_{.15}<e^6$.
Taking absolute values before multiplication yields the same majorant for the
exponential series and for the product expansion used above.

\lead{Cutoffs}With $M=840$, the discarded mass of $A$ is at most $e^{6-.15M}$. For a retained
coefficient $A_j$ with $0\le j\le M$ the same bound applies to the terms with $j+k>M$,
provided both factors are weighted by their unsigned indices before multiplication.
The loss from $k>115$ is at most $e^{12-232\hat h}$ because $t^k\le e^{-232\hat h}$ on
this range. Since each error is smaller than $10^{-50}$, the program widens the
interval for every retained coefficient by $2\cdot10^{-50}$ on each side before
extending the truncated sequence by zero outside $[-M,M]$ for the convolutions.

To account for the further error arising in these convolutions, take $B_j=A_j$ for
$|j|\le M$ and $B_j=0$ elsewhere. The estimates $|A-B|_0\le e^{6-.15M}$ and
$|A|_0,|B|_0\le e^6$ imply $|A*A-B*B|_0\le2e^{12-.15M}$ and bound the mass of $A*A$
beyond $M$ by $e^{12-.15M}$. Since the weights $w_j$ for $j>0$ belong to $(0,1)$ at
the reference, the resulting errors are less than $10^{-46}$ in $E,L_h$ and less than
$10^{-34}$ in the moments and the squared projection test, where we have used $10^5$
as an upper bound for the absolute entries of the inverse Gram matrix.

In the formula for $L_n$, every omitted product with indices $j,j\pm n$ satisfies
$x=|j|+|j\pm n|>M$ and $x\ge n$. Within each shifted sum the index pair determines $n$
uniquely, so even after summation over $n$ we need only multiply the weighted product
bound $e^{12}$ by the maximum of $x^i e^{-.15x}$ over $x\ge M$. This maximum is $M^i
e^{-.15M}$ for $0\le i\le4$. The same majorant applies to the omitted term involving
$t^nA_n$ because $|\hat\lambda|+2|A_0|\le 3+2e^6$, and a factor of $20$ suffices for
all three terms together. The final row of the table includes the additional factor
$4\sqrt n$ needed to normalize the derivatives in \sect{sec:inward}.

\par\Needspace{12\baselineskip}
\begin{center}
\small
\begin{tabular}{@{}llrl@{}}
\toprule
Quantity & Cutoff or omission & Error bound & Test in \texttt{verify\_sharp.py}\\
\midrule
$A_j$, $0\le j\le M$ & $j+k>M$ & $e^{6-.15M}$ & $<10^{-50}$\\
$A_j$, $0\le j\le M$ & $k>115$ & $e^{12-232\hat h}$ & $<10^{-50}$\\
$\sum |L_n|$ & $|j|,|j\pm n|\le M$ & $20e^{12-.15M}$ & $<10^{-45}$\\
$\sum n^3|L_n|$ & same & $20M^3 e^{12-.15M}$ & $<10^{-36}$\\
$4\sum_{n>2M}n^{7/2}|L_n|$ & $n>2M$ & $80M^4e^{12-.15M}$ & $<10^{-32}$\\
\bottomrule
\end{tabular}
\end{center}
The last three rows bound the total contributions of the omitted terms. For the
retained sums of $|L_n|$ and $n^3|L_n|$ through $2M$ the program tests the respective
thresholds $10^{-34}$ and $10^{-26}$. Combining these tests with the truncation bounds
gives the following enclosures.

\begin{lemma}[Reference bounds]\label{lem:reference}
The polynomial satisfies the reference bounds in \sect{sec:bounds} with
$\epsilon<10^{-28}$. Including the contributions of all discarded tails, we have
\begin{align*}
 |\hat C|&<2\cdot10^{-48},\quad |L_h|<2\cdot10^{-43},\\
 \sum |L_n|&<2\cdot10^{-34},\qquad \sum n^3|L_n|<2\cdot10^{-26},\\
 |\hat F-2.53982622109317673340663075395191137|&<2\cdot10^{-35}.
\end{align*}
\end{lemma}
\begin{proof}
We evaluate the preceding identities with the outward rounding described in
Appendix~\ref{app:arith}, testing each coefficient and moment bound before rounding
the values for display. The estimate for $A_0$ follows from its individual coefficient
enclosure, and the terms of $j_n$ above index 355 contribute less than $e^6
e^{-355\hat h}<10^{-40}$ in absolute sum. This verifies all the bounds in
\sect{sec:bounds}, including $g_3(\hat h)>.230$ via the gradient identity for the
third mode.

It remains to express the residual in the coordinates of the comparison. For $n\ge3$
the passage from $c_n$ to $Y_n$ multiplies the derivative by
\[
 \frac{e^{n\hat h}}{v_n(\hat h)}
 =\frac{\sqrt{4n\hat h}}{\sqrt{1-e^{-4n\hat h}-4n\hat h e^{-2n\hat h}}}<4\sqrt n .
\]
The width residual $L_h/\hat h$ was evaluated at fixed middle coefficients $b_n$,
whereas $e_h$ requires that $B,Y$ remain fixed. Since $c_n=e^{nh}b_n$, differentiation
at fixed $b$ gives $\partial_h c_n=nc_n$. At fixed $B,Y$ the derivative equals $c_1$
for the fundamental mode and $(n-v_n'/v_n)c_n$ for $n\ge3$. The difference between the
two derivatives thus yields
\begin{equation}\label{eq:widthconversion}
 e_h=\frac{L_h}{\hat h}-
       \sum_{\substack{3\le n\le355\\n\ {\rm odd}}}
       \frac{v_n'(\hat h)}{v_n(\hat h)}\,c_nL_n .
\end{equation}
The contribution of the fundamental mode cancels. Writing $M_j=\sum n^j|L_n|$, we have
from \sect{sec:deriv} the bound $v'_n/v_n\le n+1/\hat h<n+2$, while the weighted
estimate gives $|c_n|\le12$. It follows that $|e_h|\le |L_h|/\hat h+357\cdot12M_0$.
The conversion factor for $B$ is $e^{\hat h}<2$, and splitting the sum at $n=100$
gives $\sum\sqrt n|L_n|\le10M_0+10^{-5}M_3$. Hence
\[
 \epsilon\le |e_h|+2M_0+4(10M_0+10^{-5}M_3)
 <1.666\cdot10^{-30}<10^{-28}.
\]
The same estimate holds uniformly for every finite truncation that contains the
reference polynomial.
\end{proof}

\Needspace{10\baselineskip}
\section{Attainment and rigidity}\label{sec:attain}
\begin{proposition}[Localized stationary solution]\label{prop:attain}
The stationary equations \eqref{eq:stat} have a unique solution satisfying both the
bounds of \sect{sec:bounds} and the localization conditions
\begin{equation}\label{eq:box}
 (h-\hat h)^2+(B-\hat B)^2+\|Y-\hat Y\|^2\le10^{-40},\qquad
 \sum_{n\ge3,\ n\ {\rm odd}} n^6|Y_n-\hat Y_n|^2\le10^{-6}.
\end{equation}
Up to the preceding normalizations, the profiles of this solution are the unique
minimizing data in degree zero.
\end{proposition}

\subsection{Finite-dimensional minimization}\label{sec:finite}
For each odd $N\ge355$ consider the minimum of $F$ over symmetric series with modes
through $N$, subject to $C=0$, $.51\le h\le.865$, $1.5\le B\le3$ and the auxiliary
constraint
\[
  L=\|Y-\hat Y\|_3\le10^{-3},\qquad
  \|Z\|_k^2=\sumn n^{2k}|Z_n|^2 .
\]
To see that this compact constraint set is nonempty, hold $\hat h,\hat Y$ fixed. The
estimate $C_B=-j_1<-.50$ holds within $10^{-46}$ of $\hat B$ because $|C_{BB}|\le1/2$
and $\hat j_1>.50875$. Since $|\hat C|<2\cdot10^{-48}$, the intermediate value theorem
allows us to close the period by changing $\hat B$ by at most $10^{-46}$. Along this
segment the endpoint estimates below give $|U|<1.8$ and hence $|F_B|\le 19\sinh(\hat
h)/\hat h<100$, so the value at any finite minimizer satisfies $F_N\le\hat
F+10^{-44}$.

We can now apply \eqref{eq:support} with the polynomial as reference. The function
$.001D_0^2-10^{-28}D_0$ is increasing for $D_0\ge10^{-20}$, and its value at
$10^{-20}$ satisfies
\[
 10^{-43}-10^{-48}>1.73\cdot10^{-44}+8\cdot10^{-48}
 \ge 2h\,10^{-44}+4|\hat C| .
\]
The preceding upper bound on the finite minimum therefore forces
\begin{equation}
 D_0<10^{-20},\qquad
 \|Z\|_2\le\|Z\|^{1/3}\|Z\|_3^{2/3}<2.2\cdot10^{-9},\quad Z=Y-\hat Y. \label{eq:close}
\end{equation}
In particular, both $h,B$ lie in the interior of their allowed intervals. Showing that
the auxiliary ball constraint is also inactive requires a separate argument, since a
small error in the area alone gives no immediate pointwise control of the angle at the
boundary. For any closed competitor in the comparison range, however, the same
quadratic estimate already yields the one-sided bound
\begin{equation}\label{eq:lower}
 2h(F-\hat F)\ge .001D_0^2-10^{-28}D_0-4|\hat C|
 \ge -2.5\cdot10^{-54}-8\cdot10^{-48}.
\end{equation}
Here $D_0$ measures the distance to the polynomial throughout this subsection. Thus
the lower enclosure for the value is available even before we prove attainment.

\subsection{Bounds for differentiating the finite problem}
We take $\|\cdot\|_{L^2}$ with respect to normalized angular measure and, for fields,
Lebesgue measure on the unit $t$ interval. In the neighborhood \eqref{eq:close} the
explicit formulas give $P_n\le 2\sqrt n$ and $p_n<.50$ for $n\ge3$. We also have
$|\partial_h P_n|\le(n+2)2\sqrt n$ by \sect{sec:deriv} and $|\partial_h p_n|\le3$ for
the same modes.

To separate the effect of the tail from changes in the first two variables, let
$U_p,\psi_p$ be the profiles at the current $h,B$ with the tail held fixed at $\hat
Y$. Setting $V=U-U_p$ and $W=\psi-\psi_p$, we obtain from Parseval's identity and
Cauchy--Schwarz
\begin{gather*}
 \|\partial_\theta^k V\|_{L^2}=\|Z\|_k/2,\qquad
 \|\partial_\theta^k W\|_{L^2}\le\|Z\|_k/(2\sqrt2),\\
 \max(\|V^{(i)}\|_\infty,\|W^{(i)}\|_\infty)\le\|Z\|_{i+2},\ i=0,1 .
\end{gather*}
The bound for $W$ follows from $p_n<.50$ and $\av{\sin^2(n\theta)}=1/2$, while the
uniform estimate uses $4\sum_{n\ge3} n^{-3}<1$. Parenthesized superscripts denote
angular derivatives.

The certificate bounds the sums $\sum_{n\ge3} n^k|\hat b_n|\cosh(n\hat h)$ by
$.193,.86,8,95$ for $k=0,1,2,3$, respectively. It follows that $|U_p|,|U|<1.8$, and
that the first three angular derivatives of $U_p,\psi_p$ have respective uniform
bounds $4,12,100$. The profiles and these derivatives differ from their hatted
counterparts by less than $10^{-14}$ in the uniform norm. To verify the last
assertion, differentiate the finite series in $h$ using $n\le355$,
$|P'_n|\le(n+2)\max_t P_n$ and $|p_n'|\le(n+2)p_n$.

By \eqref{eq:deriv} and \eqref{eq:close} the $L^2$ changes in $U,\psi$ between the
reference and the minimizer are less than $5\cdot10^{-20}$. The $B$ equation
determines $\lambda_N=E_B/j_1$, and the bounds $|\sinh(2U)|<19$, $2\cosh(2U)<40$ and
$j_1>.50$ give $|\lambda_N-\hat\lambda|<10^{-15}$. The $h$ equation also holds, since
the auxiliary ball is defined in the independent $Y$ coordinates.

For the details of these estimates, observe that near the reference $nh\ge3(.60499)$
whenever $n\ge3$. The formula for $p_n$ in \sect{sec:deriv} gives $\cosh(nht)/v_n\le
2\sqrt n$ as well as the derivative bounds used above. Variation in $h,B$ alone
changes the first three angular derivatives of the polynomial by at most
$2(357)(96)10^{-20}$. To estimate the multiplier, write
$E_B=2\int_0^1\av{\sinh(2U)\sinh(ht)\cos\theta}\ddt$ and note that the fundamental
test function changes by at most $1.2\cdot10^{-20}$ in $L^2$. With $\Delta$ denoting
the change from the polynomial, we obtain
\[
 |\Delta E_B|\le 2\big(40\cdot5\cdot.65+19\cdot1.2\big)10^{-20},
 \qquad |\Delta j_1|\le 5\cdot10^{-20}.
\]
Consequently $|\lambda_N-\hat\lambda|\le 2(|\Delta E_B|+\hat\lambda|\Delta j_1|+|\hat
e_1|)<10^{-15}$. This argument remains valid even when the auxiliary constraint is
active, since its definition involves neither $h$ nor $B$.

\subsection{Inactivity of the auxiliary constraint}\label{sec:inward}
Denote the gradient in the retained tail variables by $D_Y$ and put $J=E+\lambda_N C$
at the finite minimizer. Our first step is to bound the gradient at $Y=\hat Y$ while
keeping $h,B,\lambda_N$ at their minimizing values. We claim that
\begin{equation}
 \|D_Y J(h,B,\hat Y)\|_3<10^{-6}. \label{eq:smallgrad}
\end{equation}
At the polynomial reference the conversion of the $c_n$ residuals introduces the
factor $4\sqrt n$ of Lemma~\ref{lem:reference}. Up to index $2M$ this multiplies the
weighted norm by at most $4\sqrt{2M}$, and beyond $2M$ the convolution estimate gives
the bound $80e^{12}M^4e^{-.15M}$. Together these contributions are smaller than
$10^{-21}$.

To control the effect of the change in parameters, test the gradient against a
sequence $(n^3 a_n)$ with $\|a\|=1$. Three integrations by parts transfer the angular
derivatives to $\sinh(2U_p)$ and $\sin\psi_p$, leaving normalized test fields of $L^2$
norm at most one. For each of the two scalar functions $f$ we use the identity
\begin{equation}
 (f(u))^{(3)}= f'(u)u^{(3)}+3f''(u)u'u''+f'''(u)(u')^3 . \label{eq:chain}
\end{equation}
The first four derivatives of $\sinh(2u)$ have respective bounds $40,80,160,320$ on
$|u|\le1.8$, while those of $\sin$ are bounded by one. In \eqref{eq:chain} the change
in the polynomial profiles therefore contributes less than $10^{-8}$ per field. The
change in the test fields is at most $3\cdot10^{-20}$ in $L^2$ by \eqref{eq:deriv} and
the bound on $p_n'$. Together with the multiplier estimate this proves
\eqref{eq:smallgrad}.

More explicitly, the product rule bounds the norms of the third derivatives of
$\sinh(2U_p)$ and $\sin\psi_p$ by $30000$ and $400$, respectively. For the differences
in \eqref{eq:chain} we may multiply the coefficients $80000+40$ and $500+1$ by
$10^{-14}$, using the product estimates in the next paragraph and including the change
in the third derivative.

\lead{An inward direction}
To construct a variation that decreases both the objective and the auxiliary norm, set
$a_n=n^6 Z_n$. Pairing $a$ with $D_YJ(Y)-D_YJ(\hat Y)$ and integrating three times by
parts, we obtain the energy contribution
\[
 2\int_0^1\av{\big(\sinh(2U)-\sinh(2U_p)\big)^{(3)} V^{(3)}}\ddt .
\]
For $f(u)=\sinh(2u)$ the term $f'(U)V^{(3)}$ alone contributes at least
$4\|V^{(3)}\|_{L^2}^2=L^2$. To estimate the remaining terms in \eqref{eq:chain}, let
primes denote angular derivatives of the profiles and use the identities
\begin{align*}
 U'U''-U_p'U_p'' &= U'V''+V'U_p'',\\
 (U')^3-(U_p')^3 &= V'\big((U')^2+U'U_p'+(U_p')^2\big).
\end{align*}
In the mixed term, multiply the first difference by $f''(U)$ and the polynomial
product $U_p'U_p''$ by $f''(U)-f''(U_p)$. This decomposition is useful because the
only second derivative that needs a uniform bound is $U_p''$. We have
$\|V\|_\infty,\|V'\|_{L^2},\|V''\|_{L^2}\le\|Z\|_2$ as well as $|U'|\le4$, the latter
following from $2.41972\cosh(.605)+.86+.001<4$. Before pairing, the remaining $L^2$
error is bounded by the product of $\|Z\|_2$ and the coefficient
\[
 80(100)+3\cdot80(12+4)+3\cdot160(4)(12)
       +160(48)+320(64)=63040<80000.
\]
For the period constraint the analogous expansion with $\sin$ gives
$100+3(12+4)+3(4)(12)+48+64=404<500$, and the leading term can decrease the lower
bound by at most $\lambda_N\|W^{(3)}\|_{L^2}^2\le (2.335/8)L^2<.30L^2$ for $L>0$.
Using \eqref{eq:smallgrad} and applying Cauchy--Schwarz to the weighted pairing, we
conclude that
\[
 D_Y J(Y)\cdot a\ge .70 L^2-(10^5\|Z\|_2+10^{-6})L .
\]
At $L=10^{-3}$ the estimate \eqref{eq:close} gives the strictly positive lower bound
$.70\cdot10^{-6}-(2.2\cdot10^{-4}+10^{-6})10^{-3}=4.79\cdot10^{-7}$. We may therefore
move in the direction $-a$, adjusting $B$ by the implicit function theorem so that
$C=0$ along the variation. The derivative of $F$ along this curve is $-D_YJ(Y)\cdot
a/(2h)<0$ because $J_B=0$, while the derivative of the squared distance defining the
ball is $-2\sum n^{12}Z_n^2<0$. Such a variation would enter the ball and decrease the
objective, contradicting minimality at any boundary point. Every finite minimizer
consequently satisfies \eqref{eq:stat} on all retained modes.

\subsection{Passage to the limit}
Extend the finite sequences by zero and extract a diagonal subsequence. Passing to the
limit in each finite partial sum preserves the uniform weighted bound. For $0\le k<3$
and any cutoff $K$, the squared tail norm of order $k$ is at most $K^{2k-6}$ times the
squared norm of order three, which implies strong convergence in every such lower
weight.

The profiles and their first angular derivatives converge uniformly up to both ends,
since the series $\sum n^{2i+1-6}$ converges for $i=0,1$ and $P_n\le2\sqrt n$. The
same bound holds for $\cosh(nht)/v_n$ when $n\ge3$. The holomorphic series is
therefore smooth in the interior and extends with one continuous derivative to the
ends, giving a regular immersion with two continuous derivatives up to the boundary.

Both closure and the value of $F$ pass to the limit, as does each fixed component of
the gradient equation by uniform convergence and \eqref{eq:deriv}. For $\partial_h E$,
convergence of the differentiated tail in $L^2$ follows from \eqref{eq:deriv} and
strong convergence of $Y$. More precisely, for fixed coefficients in the ball the
width derivative of the profile series has a uniform tail bounded by a constant times
$\|Y\|_3(\sum_{n>N}n^{-3})^{1/2}$, since $|\partial_hP_n|=O(n^{3/2})$ near the
limiting width. This estimate justifies differentiation of the limiting energy, while
the uniform bound on $p_n'$ gives convergence of the differentiated period.

The limit thus solves \eqref{eq:stat}. Comparing with the corrected polynomial and
using \eqref{eq:support}, we obtain
\[
 \hat F-10^{-44}< F_*<\hat F+2\cdot10^{-44}.
\]
The lower endpoint follows by minimizing $.001D_0^2-10^{-28}D_0$ and using $|\hat
C|<2\cdot10^{-48}$.

\lead{Transfer of the enclosures}By the $L^2$ bound on the change in $U$, the sequence of coefficients $S_n$ changes by
less than $10^{-16}$ in the sequence norm with values in $L^2(0,1)$. This follows from
Parseval's identity and the Lipschitz bound $40$, and the resulting moment errors lie
within the margins in \sect{sec:bounds}. For $j$ the same reasoning applies with
Lipschitz constant one.

The sum of the absolute changes in the higher coefficients $b_n$ is less than
$10^{-12}$ by \eqref{eq:close}, summability of $p_n^2$ and the derivative bound for
the finite polynomial. Consequently the exact limit satisfies every reference bound,
including $g_3(h_*)=\lambda_*j_3p_3(h_*)>.230$. This permits us to use the exact
stationary equations throughout the equality argument.
\subsection{Global minimality and uniqueness}
The limit satisfies the real constraint, and since the middle angle is odd and $w=0$,
the imaginary period vanishes as well. We thus obtain an admissible immersion, whose
geometry we examine in \sect{sec:crossing}. Since $F_*<2.54$, it suffices to compare
this immersion with degree-zero competitors satisfying $F\le2.54$.

We now apply \eqref{eq:support} with the limit as reference, so that $\epsilon=0$.
Although the original competitor and the reference both close, the projected
competitor need not. Its period term cancels when Lemma~\ref{lem:symmetry} is combined
with \eqref{eq:support}, giving
\begin{align*}
 2h(F-F_*)&\ge .001\big((h-h_*)^2+(B-B_*)^2+\|Y-Y_*\|^2\big)\\
 &\quad +(4-\lambda)\av{\cosh w-1}+(d_2-\lambda/2)\av{\chi^2}.
\end{align*}
The contribution of the tail can be expressed directly in terms of the alignment
defect that motivated the comparison. For odd $n$ define
$s_n(g)=2\av{\operatorname{Im}\Dg(0,\theta) \sin(n\theta)}$ in the chosen angular
normalization. Since the corresponding sine coefficient of $\phi$ is $s_n(g)/n^2$, we
have $B=s_1(g)$ and
\[
 \|Y-Y_*\|^2=\sumn
 \frac{\big(\sqrt{d_n(h)}\,s_n(g)
         -\sqrt{d_n(h_*)}\,s_n(g_*)\big)^2}{n^4}.
\]
In degree zero the estimate thus measures deviation from the \emph{nonzero} defect
profile of the minimizing annulus, whereas the catenoidal reference in
\eqref{eq:remainder} has identically vanishing defect.

Positivity of all three coefficients in the lower bound forces the normalized data to
coincide whenever equality holds. These middle data determine the logarithm by
analytic continuation, and integrating the Weierstrass differential recovers the
immersion up to translation. The remaining rigid symmetries arise from the coordinate
choices made earlier.

To prove uniqueness within the stated neighborhood, consider two solutions satisfying
the reference bounds and write $d^2=(h_1-h_2)^2+(B_1-B_2)^2+\|Y_1-Y_2\|^2$. Taking
each solution in turn as the exact reference in \eqref{eq:support} gives
\[
 F_1-F_2\ge\frac{.005d^2}{2h_1},\qquad
 F_2-F_1\ge\frac{.005d^2}{2h_2}.
\]
Adding the inequalities forces $d=0$, and the $B$ equation then fixes the multiplier
because $j_1>0$. Since all subsequential limits agree, the sequence converges in every
weight of order less than three, proving Proposition~\ref{prop:attain}. Dividing the
enclosure of $F_*$ by that of $f_c$ in Appendix~\ref{app:arith} establishes
\eqref{eq:main} for $k=0$.

\section{Geometry of the minimizing annulus}\label{sec:crossing}
Substituting the solution of Proposition~\ref{prop:attain} into \eqref{eq:shape}, we
find that at $s=0$ the logarithm has components $u=0$ and $v=\psi_*$. Parity and the
real period constraint force the angular means of both $g_*$ and $g_*^{-1}$ to vanish
there. Since holomorphic periodicity makes these means independent of $s$, the
immersion closes and its horizontal flux vanishes.

The third coordinate $as$ ensures that the surface spans the slab and is proper in its
interior, while the metric in \sect{sec:geometry} gives regularity throughout. The
middle section is shortest because its speed is identically $a$ and the speed on any
level is $a\cosh u\ge a$.

\subsection{The crossing}
After a fixed rotation and rescaling of the horizontal plane, the tangent along the
section at level $s$ takes the form
\begin{gather*}
 (\xi',\eta')=\cosh(u(s,\theta))(\cos v,\sin v),\\
 v=B_*\cosh s\sin\theta+\sumn b_n^*\cosh(ns)\sin(n\theta).
\end{gather*}
To control its direction uniformly up to the boundary, we use the estimates
\begin{equation}\label{eq:tailgeometry}
 \sumn |b_n^*|\cosh(nh_*)<.194,\qquad
 \sumn n|b_n^*|\cosh(nh_*)<.87 .
\end{equation}
The corresponding bounds at the polynomial are $.193,.86$. By Cauchy--Schwarz the
change due to $Z$ is bounded, for $i=0,1$, by
\[
 \nrm{Z}_3\left(4\sum_{n\ge3} n^{2i+1-6}\right)^{1/2}<.001,
\]
while the correction arising from variation of the width in the finite polynomial is
less than $10^{-12}$. The computed polynomial sums are in fact below $.192$ and
$.851$, leaving a strict margin in both estimates.

We first show that $0<v<\pi$ throughout $0<\theta<\pi$. For the lower bound we use
$|\sin(n\theta)|\le n\sin\theta$, which leaves a contribution of at least
$(B_*-.87)\sin\theta$, and for the upper bound we use $2.41972\cosh(.605)+.194<\pi$.
On the part of the first quadrant where $\sin\theta\le.75$ the phase derivative is
positive by $2.41970(.66)>.87$. Throughout the rest of the quadrant we have
$v\ge2.41970(.75)-.194>\pi/2$. It follows that $v$ crosses $\pi/2$ exactly once in the
first quadrant.

Choosing the initial point of the section to be $(0,0)$, we see that $\eta$ is even
and strictly increasing on $(0,\pi)$, whereas $\xi$ is odd. Hence any double pair must
have parameters $\theta,-\theta$. Symmetry of $\xi'$ about $\pi/2$ and closure give
$\xi(\pi/2)=\xi(\pi)=0$. The single change of sign of $\xi'$ now implies that $\xi$ is
strictly positive on $(0,\pi/2)$ and strictly negative on $(\pi/2,\pi)$.

The only double pair is therefore $\pm\pi/2$, and the crossing is transverse because
$\pi/2<v(s,\pi/2)<\pi$. All these estimates hold throughout the closed slab,
completing the proof of Theorem~\ref{th:main}.\hfill$\square$

\subsection{Alignment at the figure-eight minimizer}\label{sec:atcrossing}
Returning to the question raised in \sect{sec:origin}, we see that the extremal
immersion cannot admit a strictly aligned lift on any open patch. Indeed,
Proposition~\ref{prop:alignment} and analytic continuation would give $\mathcal
D_{g_*}\equiv0$, which is incompatible with closure in degree zero. At the middle
crossing we can describe the failure of alignment more precisely.

\begin{corollary}\label{cor:critical}
The only critical points of the Gauss map $g_*$ in the open cylinder are the two
preimages of the double point of the middle section. Both are simple, and at each of
them $|\mathcal D_{g_*}|>1.34$.
\end{corollary}
\begin{proof}
In the expansion $x_*'=B_*\cosh z+\sumn n b_n^*\cosh(nz)$ every term vanishes at
$z=\pm\ii\pi/2$. On the boundary circles $s=\pm r$, with $r<h_*$ sufficiently close to
$h_*$, the fundamental term has modulus at least $B_*\sinh r>.87$ and the sum of all
higher terms has modulus less than $.87$ by \eqref{eq:tailgeometry}.

In the annular coordinate $\zeta=e^z$ we may therefore deform the derivative linearly
to its fundamental term without introducing zeros on either boundary circle. By the
argument principle the number of zeros in $e^{-r}<|\zeta|<e^r$ is the same as for
$B_*(\zeta+\zeta^{-1})/2$. Letting $r$ tend to $h_*$ gives exactly two zeros counted
with multiplicity, so the two already identified are simple. Since $g_*'=g_*x_*'$,
they are precisely the critical points of the Gauss map. Finally, the inequalities
$\cosh(nh_*)\ge n^2h_*^2/2$ and $h_*>.60$ give
\[
 |x_*''(\pm\ii\pi/2)|
 \ge B_*-\sumn n^2|b_n^*|
 >2.41970-\frac{2(.194)}{(.60)^2}>1.34 .
\]
\end{proof}
The middle crossing thus has two preimages at which the Gauss map branches while the
immersion remains regular. At both points the defect $\mathcal D_{g_*}$ is well
defined and nonzero despite the singularity of the quotient in
\eqref{eq:detconnection}.

\subsection{Flux and coverings}\label{sec:flux}
\begin{corollary}
Requiring nonzero horizontal flux leaves the infimum in \eqref{eq:main} unchanged in
every degree, although it precludes attainment. In degree zero one may choose the
approximating surfaces to have ordinary figure-eight sections at every height. For
$|k|\ge2$, excluding repeated covers likewise turns the minimum in
Proposition~\ref{prop:flux} into an unattained infimum, even under the vertical flux
condition.
\end{corollary}
\begin{proof}
In degree zero we perturb $x_*$ by adding $\tau\cosh(2z)+\alpha(\tau)\sinh z$.
Reflection symmetry reduces the period condition to the scalar equation
\[
 \av{\cosh(\tau\cos2\theta)\cos(\psi_*+\alpha(\tau)\sin\theta)}=0 .
\]
Its derivative with respect to $\alpha$ at the origin is $-j_1\ne0$, so the implicit
function theorem gives a solution with $\alpha(0)=\alpha'(0)=0$. Closure implies
$\av{g_\tau}=\av{\sinh u_\tau\,e^{\ii v_\tau}}$. At zero the derivative of the real
part of $\av{g_\tau}$ for $g_\tau=\exp(x_*+\tau\cosh(2z)+\alpha(\tau)\sinh z)$ is
$\av{\cos2\theta\cos\psi_*}\ne0$, since $J_2(B_*)>.4$ and the contribution of the tail
is less than $.043$.

The implicit function theorem preserves the transverse pair, uniformly in height by
compactness of the closed height interval. Uniform local injectivity excludes new
pairs approaching the diagonal, and compactness excludes them away from the original
pair and the diagonal. The resulting annuli approach $F_*$ with nonzero horizontal
flux. Since equality requires vertical flux, the infimum is unchanged and cannot be
attained under the new restriction.

\lead{Nonzero winding}When $k\ne0$ consider $g_\epsilon=\exp(kz+\epsilon\cosh(kz))$. On the middle circle we
have $u=\epsilon\cos(k\theta)$ and $v=k\theta$, so the Weierstrass formula reduces
closure to $\av{\cosh u\,e^{\ii v}}=0$ and gives the horizontal flux in complex
notation as $-2\pi a\av{\sinh u\,e^{\ii v}}$. The mean of $\cosh u\,e^{\ii v}$
vanishes under a half-turn in $k\theta$, whereas the mean of $\sinh u\,e^{\ii v}$ has
nonzero real part for real $\epsilon\ne0$ because its real integrand has constant sign
away from the zeros of the cosine. We obtain closed annuli with nonzero horizontal
flux converging to the minimizing cover. Here the horizontal flux may tend to zero,
which is why the same infimum persists without being attained.

\lead{Excluding repeated covers}Given $m=|k|\ge2$, choose $n>m$ relatively prime to $m$ and set
$g_\epsilon=\exp(kz+\epsilon\sinh(nz))$ with real $\epsilon\ne0$. The frequencies of
$g_\epsilon^{\pm1}$ lie in $\pm k+n\mathbb Z$, which excludes zero in both cases. Both
means therefore vanish, giving closure and vertical flux.

Any angular period $\beta$ of $g_\epsilon$ must also be a period of its logarithmic
derivative. Hence $n\beta$ and then $k\beta$ are multiples of $2\pi$, so coprimality
rules out any nontrivial covering. On the fixed closed cylinder these immersions
converge smoothly to the minimizing cover, proving sharpness of the infimum in the
restricted class.
\end{proof}

\subsection{Comparison with the rational examples}\label{sec:rational}
At the end of \cite{M} Matinpour asks how the degree-zero minimizer is related to the
examples in Theorem~4.1 of that paper. The branch values of the Gauss map allow us to
distinguish our minimizer from the explicit family displayed there.

\begin{proposition}
No member of the rational family displayed in \cite[proof of Theorem~4.1, p.~1120]{M}
agrees with the immersion \eqref{eq:shape} after conformal reparametrization, even
allowing for symmetries of the slab.
\end{proposition}
\begin{proof}
In the vertical frame the data of \cite[Theorem~4.1]{M} have Gauss map $g=Q/P$ and
height differential $\omega=cPQw^{-3}\dd w$, where $P=p_-+p_0w+p_+w^2$ and $Q$ has the
analogous form. The coefficients are all nonzero and satisfy
$p_0^2+2p_-p_+=q_0^2+2q_-q_+=0$. These relations are preserved by rotation,
interchange of numerator and denominator, and conjugation of the coefficients.

Suppose that such data represent our minimizer. Its Gauss map $g_*$ has critical
points at $\pm\ii\pi/2$ because all the odd cosine terms vanish there. The
corresponding values $e^{\pm\ii\beta}$ are distinct, with
$\beta=\psi_*(\pi/2)\in(3\pi/4,\pi)$ by $B_*-.043>3\pi/4$. Since the rational map $g$
has degree at most two and two distinct critical values, it has degree exactly two and
these are its only branch values.

Translation by $\ii\pi$ on the cylinder sends $g_*$ to $1/g_*$ while preserving the
height differential. To see that this local symmetry lifts to a M\"obius map $L$ on
the $w$-sphere, send the critical points and their images separately to $0,\infty$. In
these coordinates the zeros and poles show that $g$ is a square up to scale. Inversion
exchanges the two branch values and therefore acts in the new target coordinate by
$y\mapsto k/y$. Its lifts in the new source coordinate have the form $w\mapsto\pm
k'/w$. One agrees locally with the given symmetry, whence $L^*\omega=\omega$ by
meromorphic continuation.

In the original coordinate the only poles of $\omega$ are $0,\infty$. Their residues
are opposite and nonzero because the height period is $2\pi\ii a$, so $L$ fixes each
pole. The identity $g\circ L=1/g$ now implies $q_\pm=\epsilon_\pm p_\pm$ with
$\epsilon_\pm=\pm1$. The critical values are the roots of
\[(q_0-yp_0)^2-4(q_--yp_-)(q_+-yp_+)=0.\]
Their product is $q_0^2/p_0^2=\epsilon_-\epsilon_+=1$, so the two signs have a common
value $\epsilon$. Nonconstancy then requires $q_0=-\epsilon p_0$, reducing the
discriminant equation to $3y^2-2\epsilon y+3=0$. Both roots have real part
$\epsilon/3$, contrary to $\cos\beta<-1/\sqrt2$. This contradiction excludes the
entire displayed family, independently of the conformal parametrization.
\end{proof}

\section{Horizontal sections and the double-cover comparison}\label{sec:comparison}
Matinpour's construction in \cite[Theorem~3.1, p.~1112]{M} seeks an annulus of
absolute degree two for which the length $L$ of the parameter circles satisfies
$L''<4L$ in the logarithmic radial coordinate. The additional symmetry imposed in
\cite[Proposition~3.2]{M} is reflection in a horizontal plane. The subsequent
comparisons of length and area in \cite[Proposition~3.3 and Theorem~3.4,
pp.~1116--1119]{M} use a centered double catenoidal cover of the same total vertical
flux.

Here one must distinguish the compatibility of the hypotheses from the behavior of the
surfaces actually constructed. No annulus can satisfy both the reflection requirement
and the strict differential inequality. For the noncatenoidal members of the reflected
family, the horizontal lengths away from the waist and the area satisfy strict
inequalities in the opposite direction.

Proposition~\ref{prop:flux} already settles the comparison of total areas, with
equality only for the centered cover. We shall obtain a quantitative comparison on
every symmetric subslab by a direct argument and then trace the discrepancy to the
change of annular coordinate. In Section~\ref{sec:asymmetric} we establish the
existence assertion of \cite[Theorem~3.1]{M} without imposing the additional symmetry.

\subsection{Length at a symmetric waist}
In the symmetric perturbation chosen by Matinpour \cite[Proposition~3.2]{M}, the
paired factors are complex conjugates on the fixed middle circle, so $|g|=1$ there.
The same conclusion follows from the assumption $|\nabla_\Sigma X_3|=1$ at the waist
in the proof of \cite[Theorem~3.4]{M}, since $|\nabla_\Sigma X_3|=1/\cosh u$. The
condition we shall use is therefore
\begin{equation}
 u(0,\theta)=0. \label{eq:waist}
\end{equation}
This forces $c=0$ in \eqref{eq:mean}. We denote the parametrized length at physical
height $as$ by $L(s)$, with primes on $L$ indicating differentiation with respect to
the dimensionless height $s$.
\begin{proposition}\label{prop:waist}
Under the waist condition \eqref{eq:waist}, let $V=\av{(v_\theta(0,\theta)-k)^2}$ be
the variance of the angular speed of the phase. Then
\[
  \frac{L''(0)}{L(0)}=k^2+V,\qquad
  L''(s)\ge(k^2+V)L(s)\quad (|s|<h).
\]
For $k\ne0$ the condition $V=0$ characterizes the centered catenoidal covers.
\end{proposition}
\begin{proof}
Differentiating the length twice and integrating by parts in the angular variable, we
obtain
\[
 L''(s)=2\pi a\av{\cosh u\,(u_s^2+u_\theta^2)} .
\]
The condition \eqref{eq:waist} gives $u_\theta=0$ on the middle circle, where the
Cauchy--Riemann equations also give $u_s=v_\theta$. Hence
\begin{equation}
 \boxed{\quad\frac{L''(0)}{L(0)}=k^2+
 \underbrace{\av{(v_\theta(0,\theta)-k)^2}}_{\displaystyle V}\ .\quad} \label{eq:waistderiv}
\end{equation}
If $V=0$, the restriction of $g$ to the middle circle has the form $e^{\ii\alpha+\ii
k\theta}$, which determines the catenoidal cover by the holomorphic identity theorem.
Thus when $|k|=2$ every other immersion satisfying \eqref{eq:waist} must obey
$L''(0)>4L(0)$. Differentiating with respect to physical height instead divides the
factor on the right by $a^2$.

\lead{A spinor expansion}To extend the estimate away from the waist under \eqref{eq:waist}, choose $S=g^{1/2}$
on the universal cover and write $S(z)=\sum_{\nu\in k/2+\mathbb Z} c_\nu e^{\nu z}$,
allowing for antiperiodicity when $k$ is odd. The identity
$1/S(z)=\overline{S(-\overline z)}$ holds on the middle circle and hence everywhere by
continuation. With $p_\nu=|c_\nu|^2$, Parseval's identity applied to $S$, its angular
derivative and their inner product gives
\[
 \sum p_\nu=1,\quad \sum 2\nu p_\nu=k,\quad
 \sum(2\nu)^2p_\nu=k^2+V,\qquad
 \frac{L(s)}{2\pi a}=\sum p_\nu\cosh(2\nu s).
\]
In these identities we have used $S_\theta=\ii v_\theta S/2$ on the middle circle and,
for the expression for $L$, the relation $\cosh u=(|S|^2+|1/S|^2)/2$. The covariance
of $(2\nu)^2$ and $\cosh(2\nu s)$ is nonnegative because both functions increase with
$|\nu|$. Indeed, twice their covariance is the mean of the product of their
differences at two independent indices. Differentiating the length expansion therefore
gives
\begin{equation}
 \boxed{L''(s)\ \ge\ (k^2+V)L(s),\qquad |s|<h.} \label{eq:length}
\end{equation}
The improvement over $k^2$ for a noncatenoidal immersion thus persists throughout the
slab.
\end{proof}

To interpret the phase variance $V$ in \eqref{eq:waistderiv} in terms of alignment,
observe that $f(\theta)=v(0,\theta)-k\theta$ is periodic and satisfies
$-f''=\operatorname{Im}\Dg(0,\theta)$. Parseval's identity therefore gives
\begin{equation}\label{eq:Vop}
              V=\av{(f')^2}=\sum_{n\ge1}\frac{\av{I_n(0)^2}}{n^2}.
\end{equation}
Under \eqref{eq:waist} and at nonzero winding, the condition $V=0$ characterizes the
centered cover and hence the existence of either aligned branch. The coefficient $k^2$
in the length comparison is determined by the angular period in the common height
coordinate and is independent of the choice of $\gamma$ in the auxiliary system.

For $k\ne0$ we can also compare the lengths themselves by applying Jensen's inequality
directly,
\[
 L(s)=2\pi a\av{\cosh u}\ \ge\ 2\pi a\cosh(ks)=L_{m,a}(s).
\]
For a noncatenoidal immersion satisfying \eqref{eq:waist} this inequality is strict at
every nonzero interior height. Indeed, equality at another level would force $u-ks$ to
vanish on both boundary circles of the intervening subcylinder, and hence everywhere
by uniqueness for the Dirichlet problem and analytic continuation.

\subsection{A direct area inequality on every symmetric subslab}\label{sec:directglobal}
Given $0<r\le h$, let $A_X(r)$ denote the parametrized area of the portion of the
annulus in $|s|<r$, and define
\[
 \mathcal B(q,r)=\pi a^2\left(2r+\frac{\sinh(2qr)}{q}\right),
 \qquad \mathcal B(0,r)=4\pi a^2r .
\]
For the centered catenoidal cover we have $\mathcal B(m,r)=A_{m,a}(r)$ whenever
$m\ge1$, with $A_{m,a}(h)=A_{m,a}$ in the notation of Proposition~\ref{prop:flux}. The
value at zero is defined by continuity alone, since no catenoidal cover has degree
zero.

The waist provides Cauchy data for the harmonic immersion. By continuing its unit
tangent harmonically we can recover the area at every height from the Fourier weights
of a single curve. The second moment of these weights is the normalized bending energy
of the waist, while the fourth also records how its curvature varies along the curve.

\Needspace{13\baselineskip}
\begin{theorem}[Area and waist curvature]\label{th:reflected}
Under \eqref{eq:waist}, let $m=|k|$, $F_3=2\pi a$ and $q=\sqrt{k^2+V}$. If the waist
is oriented so that its signed curvature $\kappa$ has integral $2\pi k$, then
\begin{equation}\label{eq:bendingV}
 q^2=\frac{a}{2\pi}\int_{\rm waist}\kappa^2\,\dd\ell,\qquad
 V=\frac{a}{2\pi}\int_{\rm waist}(\kappa-k/a)^2\,\dd\ell .
\end{equation}
Moreover, on every symmetric subslab with $0<r\le h$,
\begin{equation}\label{eq:globalwaist}
 \boxed{\quad A_X(r)\ \ge\ \mathcal B(q,r)\
       \ge\ \mathcal B(m,r)+\frac{4\pi a^2}{3}Vr^3 .\quad}
\end{equation}
Equality in either bound for a single positive $r$ characterizes the centered
catenoidal covers of nonzero degree, and the coefficient of $Vr^3$ is optimal as
$r\downarrow0$.
\end{theorem}
\begin{proof}
Introduce physical height $y=as$ and its conjugate coordinate $t=a\theta$ of period
$F_3$, writing $X=(U(y,t),y)$ with the horizontal plane identified with the complex
plane. Equations \eqref{eq:horizontal} and \eqref{eq:waist} give $U_y(0,t)=0$ and
$|U_t(0,t)|=1$, so $\Gamma(t)=U(0,t)$ parametrizes the waist by arclength. Since its
tangent has argument $v(0,t/a)-\pi/2$, the curvature satisfies $\kappa=v_\theta/a$,
proving \eqref{eq:bendingV}.

These coordinates also give a direct geometric explanation of the obstruction to the
proposed length comparison. Indeed, if $\ell(y)=L(y/a)=\int_0^{F_3}|U_t(y,t)|\,\dd t$,
then $U_{ty}=0$ at the waist, so harmonicity and integration by parts over one period
yield
\begin{equation}\label{eq:curvevariation}
 \ell''(0)=-\int_0^{F_3}\Gamma'\cdot\Gamma'''\,\dd t
    =\int_0^{F_3}\kappa^2\,\dd t
    \ge\frac{(2\pi k)^2}{F_3}.
\end{equation}
The final inequality follows from Cauchy--Schwarz, with equality precisely when the
curvature is constant.

\lead{Harmonic continuation of the tangent}
Write $\Gamma'(t)=\sum_{n\in\mathbb Z}d_n e^{\ii nt/a}$ and set $p_n=|d_n|^2$. In the
rest of this argument $p_n$ denotes the Fourier weight of the tangent, distinct both
from the spinor weights used for length and from the multipliers of
\sect{sec:quadratic}. Closure implies $d_0=0$, and the complex nature of the tangent
requires us to keep positive and negative frequencies separately. Applying Parseval's
identity, in particular to the expression
$\operatorname{Im}(\overline{\Gamma'}\Gamma'')=\kappa$, we obtain
\[
 \sum_n p_n=1,\qquad \sum_n n p_n=k,\qquad
 \sum_n n^2p_n=q^2,\qquad \sum_n(n-k)^2p_n=V .
\]
Since every Fourier coefficient of the harmonic vector $U_t$ has vanishing normal
derivative at $y=0$, its value at height $y$ is $d_n\cosh(ny/a)$. Conformality
identifies the area density in the coordinates $(y,t)$ with $|U_t|^2$, so the area per
unit height is
\begin{equation}\label{eq:density}
 D_X(y)=\int_0^{F_3}|U_t(y,t)|^2\,\dd t
       = F_3\sum_n p_n\cosh^2(ny/a).
\end{equation}
The Gauss map gives another derivation of the same expansion. Writing $g(z)=\sum_n g_n
e^{nz}$, we obtain the reflection identity $1/\overline{g(z)}=g(-\overline z)$ by
analytic continuation from the waist. Equation~\eqref{eq:horizontal} consequently
takes the form
\[
 U_t(y,t)=-\tfrac{\ii}{2}\big(g(z)+g(-\overline z)\big)
         =-\ii\sum_n g_n\cosh(ny/a)e^{\ii nt/a},
 \qquad z=(y+\ii t)/a.
\]
In particular, the weights in the area formula are $p_n=|g_n|^2$, whereas the length
formula involves the Fourier coefficients of $g^{1/2}$.

Integrating first on interior subslabs and then using monotone convergence at the
ends, we obtain the exact representation
\begin{equation}\label{eq:areamixture}
               A_X(r)=\sum_n p_n\mathcal B(|n|,r).
\end{equation}
For each fixed $r$ greater than zero, the function represented by the series
\[
 \mathcal B(\sqrt{\xi},r)
 =\pi a^2\left(2r+\sum_{j=0}^\infty
                      \frac{(2r)^{2j+1}\xi^j}{(2j+1)!}\right)
\]
is increasing and strictly convex for $\xi\ge0$. Applying Jensen's inequality to
$\xi=n^2$ proves the first inequality in \eqref{eq:globalwaist}. To obtain the second,
retain the term $j=1$ in the difference between the series evaluated at $q^2$ and
$m^2$. Every remaining term is positive when $V>0$.

\lead{Rigidity}
Equality in Jensen's inequality forces $n^2$ to be constant on the support of the
weights. Closure excludes a constant tangent, and the two frequencies $\pm N$ with
$N>0$ cannot both occur, since the Fourier coefficient of order $2N$ in $|\Gamma'|^2$
would then be $d_N\overline{d_{-N}}\ne0$. Only one mode remains, necessarily
$n=k\ne0$, giving $V=0$.

Conversely, $V=0$ implies concentration on the single frequency $k$, and closure
excludes $k=0$. Proposition~\ref{prop:waist} then gives the centered cover, which
attains equality in both estimates. To see the sharpness of the cubic term, fix a
noncatenoidal immersion and use analyticity near the waist in \eqref{eq:density} to
obtain
\[
 A_X(r)-\mathcal B(m,r)=
      \frac{4\pi a^2}{3}Vr^3+O(r^5).
\]
Since the examples in \sect{sec:example} have $V>0$, the cubic coefficient cannot be
increased uniformly as the width tends to zero. The global inequalities themselves
remain valid even for families that vary with the slab thickness.
\end{proof}

\subsection{The fourth spectral moment}\label{sec:fourth}
In the first inequality of \eqref{eq:globalwaist} we replaced the squared frequency
$n^2$ by its mean under the weights $p_n$. The amount lost in this step admits a lower
bound in terms of the variance of $n^2$, which has a direct geometric interpretation
on the waist.

\begin{corollary}[Fourth spectral moment of the waist tangent]\label{cor:fourth}
Under the hypotheses of Theorem~\ref{th:reflected}, define the fourth moment and the
variance of the squared frequency by
\[
 M_4=\sum_{n\in\mathbb Z}n^4p_n,\qquad
 \Delta_4=\operatorname{Var}_p(n^2)
          =\sum_n(n^2-q^2)^2p_n=M_4-q^4 .
\]
For every $0<r\le h$ we then have
\begin{equation}\label{eq:fourth}
 \boxed{\quad A_X(r)-\mathcal B(q,r)
           \ \ge\ \frac{4\pi a^2}{15}\,r^5\Delta_4 .\quad}
\end{equation}
Equality for a single positive $r$ characterizes the centered catenoidal covers of
nonzero degree, and the coefficient is optimal as $r\downarrow0$. Moreover, evaluating
all angular derivatives at the waist, we have
\begin{equation}\label{eq:fourthphase}
 \Delta_4
  =\av{v_{\theta\theta}^2}+\av{(v_\theta^2-q^2)^2}
  =\av{|\Dg(0,\cdot)|^2}+\av{(v_\theta^2-q^2)^2}.
\end{equation}
\end{corollary}
\begin{proof}
Since the waist is an interior analytic curve, the Fourier coefficients of its tangent
decay exponentially and all the moments $M_{2j}=\sum_n n^{2j}p_n$ are finite.
Expanding the two terms in the difference by means of \eqref{eq:areamixture} and using
$M_2=q^2$, we obtain
\begin{equation}\label{eq:momentseries}
 A_X(r)-\mathcal B(q,r)
  =\pi a^2\sum_{j=2}^{\infty}
     \frac{(2r)^{2j+1}}{(2j+1)!}\big(M_{2j}-q^{2j}\big).
\end{equation}
Each moment difference is nonnegative by Jensen's inequality applied to the function
$\xi\mapsto\xi^j$ at $\xi=n^2$. Monotone convergence from interior subslabs extends
the identity to $r=h$. Keeping the term $j=2$ alone proves \eqref{eq:fourth}, since
$2^5/5!=4/15$.

If equality holds for some $r>0$, the moment difference for $j=3$ must vanish. Strict
convexity of $\xi^3$ on $[0,\infty)$ then forces $n^2$ to be constant on the support.
The rigidity argument in Theorem~\ref{th:reflected} identifies the centered covers as
the only possibilities, and every moment difference indeed vanishes for such a cover.

For any fixed noncatenoidal immersion the same series gives
\[
 \lim_{r\downarrow0}
 \frac{A_X(r)-\mathcal B(q,r)}{r^5\Delta_4}
     =\frac{4\pi a^2}{15},
\]
because $\Delta_4>0$ and the sum of the remaining terms is $O(r^7)$. The family in
Section~\ref{sec:example} thus establishes sharpness of the coefficient.

To express the variance in terms of the curve itself, write
$T(\theta)=\Gamma'(a\theta)=-\ii e^{\ii v(0,\theta)}$. Parseval's identity and the
condition $|T|=1$ yield
\[
 \Delta_4=\av{|T_{\theta\theta}+q^2 T|^2},\qquad
 T_{\theta\theta}+q^2T
    =\big(\ii v_{\theta\theta}-v_\theta^2+q^2\big)T .
\]
Since $u(0,\theta)=0$ along the waist, holomorphicity gives $\Dg(0,\theta)=-\ii
v_{\theta\theta}(0,\theta)$ there, and the real and imaginary parts of the preceding
expression give the two summands in \eqref{eq:fourthphase}.
\end{proof}

In the arclength variable $t$ the relations $v_\theta=a\kappa$ and
$v_{\theta\theta}=a^2\partial_t\kappa$ give a formula involving only the geometry of
the waist,
\[
 \Delta_4=\frac{a^4}{F_3}\int_0^{F_3}
       \left((\partial_t\kappa)^2+
             \big(\kappa^2-q^2/a^2\big)^2\right)\,\dd t .
\]

\lead{Quantitative rigidity and the cofactor operator}
When $m\ge1$ we may compare directly with the catenoidal cover by retaining the terms
$j=1,2$ in the expansion of $\mathcal B(q,r)-\mathcal B(m,r)$. Combining these terms
with \eqref{eq:fourth} gives
\[
 A_X(r)-A_{m,a}(r)\ \ge\
 4\pi a^2\left(\frac{Vr^3}{3}
       +\frac{r^5}{15}\big(\Delta_4+2m^2V+V^2\big)\right).
\]
The coefficient in parentheses at order five satisfies $\Delta_4+2m^2V+V^2=M_4-m^4$,
so for each fixed immersion the difference between the two sides is $O(r^7)$ as
$r\downarrow0$.

This refinement brings us back to the cofactor operator $\Hop$ and the alignment
defect $\Dg$ that it suggested. At the waist the defect is purely imaginary and has
zero mean, whence $\av{|\Dg(0,\cdot)|^2}=\sum_{n\ge1}\av{I_n(0)^2}$. Substituting
\eqref{eq:Vop} and \eqref{eq:fourthphase} into the preceding estimate, we find
\begin{equation}\label{eq:imcontrol}
 A_X(r)-A_{m,a}(r)\ \ge\
 4\pi a^2\sum_{n\ge1}
       \left(\frac{r^3}{3n^2}+\frac{r^5}{15}\right)
              \av{I_n(0)^2}.
\end{equation}
The cubic and fifth-order contributions can be added because they estimate successive
differences, namely $\mathcal B(q,r)-\mathcal B(m,r)$ and $A_X(r)-\mathcal B(q,r)$. In
particular, the fifth-order term controls the full mean square of the defect without
diminishing the weight of the higher angular frequencies. Under \eqref{eq:waist} the
right-hand side of \eqref{eq:imcontrol} vanishes precisely when the aligned lifts of
Proposition~\ref{prop:alignment} exist locally.

The complementary estimate \eqref{eq:remainder} involves the real part of $\Dg$
throughout the cylinder. Although the cofactor construction led to the choice of this
differential, the harmonic continuation argument uses only the immersion.

\subsection{Reflection that exchanges sheets}\label{sec:exchange}
Although the data in \cite[Proposition~3.2]{M} have a waist fixed pointwise by
reflection, one might ask whether the proposed strict differential inequality could
hold if reflection merely preserved the image. We show that this weaker symmetry still
rules it out at the middle level.

For this purpose we may start with a proper immersion on a finite interval of
logarithmic radii and assume that the lengths of its parameter circles satisfy
$L''<4L$. Comparison with the solution of $f''=4f$ having the same Cauchy data at an
interior level bounds $L$ in both directions. By conformality $\iint |X_s|\,\dd
s\,\dd\theta=\int L\,\dd s<\infty$, so some radial ray has finite length. Since the
level diameters are uniformly bounded as well, the entire image is bounded. Properness
now gives compact preimages of closed interior subslabs, allowing us to apply the
height reduction of \sect{sec:height}.

\begin{lemma}\label{lem:exchange}
Suppose $|k|=2$ and assume that reflection $\mathcal R$ in the middle plane preserves
the image of the annulus in the height cylinder. Then $L''(0)\ge4L(0)$, with equality
only for the centered double catenoidal cover.
\end{lemma}
\begin{proof}
We first show that embedded patches of $X$ and $\mathcal R X$ coincide on an open set.
Cover both parameter domains by countably many charts on which the immersions are
embeddings. Two distinct real analytic surface germs intersect in a set of zero area,
as one sees by representing them locally as graphs over a common plane and applying
the zero-set theorem to their difference. Countably many such intersections cannot
cover an open patch.

On coincident patches local inversion gives a conformal or anticonformal map whose
first component is $-s$. The Cauchy--Riemann equations and real analytic continuation
therefore give the identity
\[
 \mathcal R X(s,\theta)=X(-s,\pm\theta+\beta)
\]
on the whole cylinder. The minus sign would force a horizontal tangent to vanish at
$s=0$, $\theta=\beta/2$. With the plus sign, applying the identity twice shows that
$2\beta$ is an angular period of $X$.

If a nontrivial rotational period exists, regularity forces the group of rotations to
be finite and its order to divide $|k|$, as explained in \sect{sec:image}. The waist
is then $\pi$-periodic. In the absence of such a period, the angle satisfies $\beta=0$
or is congruent to $\pi$ modulo $2\pi$. When $\beta=0$ the horizontal part of $X_s$
vanishes along the waist and Proposition~\ref{prop:waist} applies. When $\beta=\pi$
the waist is again $\pi$-periodic.

In the remaining case both the speed and the oriented unit tangent have period $\pi$.
It follows that $v(0,\theta+\pi)-v(0,\theta)=\pi k=\pm2\pi$, so $B(\theta)=\sqrt{\cosh
u(0,\theta)}\,e^{\ii v(0,\theta)/2}$ is antiperiodic under a half-turn and
consequently has zero mean. At $s=0$ we thus obtain
\[
 \frac{L''-4L}{a}
 =4\int_0^{2\pi}(|B'|^2-|B|^2)\,\dd\theta+
     \int_0^{2\pi}\frac{u_\theta^2}{\cosh u}\,\dd\theta\ \ge0 .
\]
This identity follows by combining the expression for $L''$ preceding
\eqref{eq:waistderiv} with $u_s=v_\theta$, and the inequality follows from the
Poincar\'e inequality on the circle. Equality first forces $u$ to be constant along
the waist and then, by equality in $\av{v_\theta^2}\ge k^2$, forces the phase speed to
be constant as well. Holomorphic uniqueness gives a double catenoidal cover, which
reflection symmetry centers in the slab.
\end{proof}

Although Lemma~\ref{lem:exchange} concerns parametrized length, the same obstruction
applies to image length whenever $L_{\rm im}$ is continuous near the waist. Indeed,
the traversal argument in \sect{sec:image} shows that the ratio $L/L_{\rm im}$ is a
positive integer and hence locally constant there, so the differential inequality
transfers to $L_{\rm im}$. The area estimate \eqref{eq:fourth} requires the stronger
pointwise condition \eqref{eq:waist}.

\subsection{The change of annular coordinate}
The proof of \cite[Theorem~3.4, pp.~1117--1119]{M} relies on the preceding length
comparison in Proposition~3.3 of that paper. To compare the expansions in absolute
degree two, let $\ell_X,\ell_C$ denote the lengths as functions of physical height
$y=as$ and let $D_X,D_C$ be the corresponding area densities, all counted with
multiplicity. At a waist fixed pointwise by reflection, the two lengths and the two
densities have the common value $2\pi a$. Combining evenness with
\eqref{eq:waistderiv} and \eqref{eq:density}, we obtain
\[
 \ell_X(y)-\ell_C(y)=\frac{\pi V}{a}y^2+O(y^4),\qquad
 D_X(y)-D_C(y)=\frac{2\pi V}{a}y^2+O(y^4).
\]
The density difference thus has vanishing constant term, in contrast to the expression
at the foot of \cite[p.~1118]{M}, and its quadratic term is positive for every
reflected noncatenoidal example satisfying \eqref{eq:waist}. Removing the constant
term alone would still leave the direction of the length comparison to be explained.

In fact, the strict inequality $L''<4L$ of \cite[Theorem~3.1, p.~1112]{M} is
incompatible with \eqref{eq:waist} in degree two by \eqref{eq:waistderiv}, and
Lemma~\ref{lem:exchange} excludes it even under symmetry of the image alone. To locate
the source of the discrepancy, we examine the reflected construction without assuming
that differential inequality.

\lead{The Laurent identity}In \cite[proof of Theorem~3.1, pp.~1113--1114]{M} two horizontal planes cut out a
portion of the surface, and a conformal map $T$ carries a round annulus onto the
resulting parameter domain. The two identities asserted for the transformed factors at
the end of the proof on p.~1114 both require equality in \cite[(2.11)]{M}. The
corresponding restriction on the Fourier support, noted in Remark~2.4 there, can be
seen directly as follows.

For a Laurent series $B(w)=\sum_{n\in\mathbb Z} b_n w^n$ with $w=r e^{\ii\theta}$,
Parseval's identity gives the exact difference
\begin{align*}
 &\int_0^{2\pi} r^2\Delta |B|^2\,\dd\theta
 -4\int_0^{2\pi}|B|^2\,\dd\theta+8\pi|b_0|^2\\
 &\hspace{22mm}=8\pi\sum_{|n|\ge2}(n^2-1)|b_n|^2r^{2n}.
\end{align*}
Since all summands are nonnegative, equality at even one positive radius forces the
Laurent series to involve only the powers $-1,0,1$, and this condition is also
sufficient.

\lead{The transformed factors}
Write $G_\pm^2=\psi_3 g^{\pm1}$ and $\psi_3(\zeta)=\zeta\phi_3(\zeta)$, where
$\phi_3(\zeta)\dd\zeta$ is the height differential. The even degree of the
construction allows us to take the indicated square roots. Under the conformal change
of annulus the transformed factors, each determined locally up to sign, satisfy
\[
 \widehat G_\pm(w)^2=\frac{wT'(w)}{T(w)}G_\pm(T(w))^2.
\]
Since height is constant on each of the two boundary circles of the round annulus, an
appropriate choice of orientation and scale gives $X_3=a\log|w|$ and hence
\begin{equation}
 wT'(w)\phi_3(T(w))=a,\qquad
 \widehat G_+(w)\widehat G_-(w)=\pm a. \label{eq:factor}
\end{equation}
If both transformed factors attained equality, they would therefore be Laurent
polynomials with nonzero constant product. The highest exponents of two Laurent
polynomials add under multiplication, as do the lowest, so the widths of their
exponent ranges would have to vanish. Both factors would be monomials, and degree two
would force their exponents to be $1,-1$ in some order. Their constant terms would
consequently both vanish, contradicting the nonzero constant terms used in \cite{M}.

The three-term calculation is exact in the original coordinate, yet even a map $T$
arbitrarily close to the identity need not preserve the two Parseval equalities. In
the symmetric construction Proposition~\ref{prop:waist} gives a strict inequality in
the opposite direction throughout the slab. The ordinary differential equation
comparison remains valid under its stated differential hypothesis, which the reflected
data fail to satisfy.

\subsection{The reflected Laurent family}\label{sec:example}
To see the effect of this change of coordinate explicitly, take $c_1=c_2=1$,
$\epsilon_1=\epsilon_2=t$ and $\delta_1=\delta_2=d=-t^2/2$ in \cite[pp.~1113,
1115]{M}, with $0<t\le1/10$. In the original annular coordinate define
\[
 P=w+t+dw^{-1},\qquad Q=w^{-1}+t+dw,\qquad
 g=Q/P,\qquad \omega=PQ\,\frac{\dd w}{w}.
\]
Here $\omega$ denotes the complex height differential. Passing to $\tau=\log w$
identifies the spinor pair in \eqref{eq:spin} as $(P,Q)/\sqrt2$, and with
$a=1+t^2+d^2$ we obtain the immersion
\[
 X=\Re\int\left(\frac{P^2-Q^2}{2},\
               \frac{\ii(P^2+Q^2)}{2},\ PQ\right)\frac{\dd w}{w}.
\]
The constant terms of $P^2,Q^2$ vanish by $t^2+2d=0$, whereas that of $PQ$ equals $a$.
Thus the complex period vector $(0,0,2\pi\ii a)$ gives closure and vertical flux $2\pi
a$. On $|w|=1$ we have $Q=\overline P$, and the term $w$ dominates the remaining terms
of $P$. The respective winding numbers of $P,Q,g$ are therefore $1,-1,-2$. Both signs
of the degree are identified in \cite[p.~1104]{M} and lead to the same comparison
here.

The involution $w\mapsto1/\overline w$ exchanges $P,Q$ up to conjugation and pulls
$\omega$ back to $-\overline\omega$. Consequently it induces horizontal reflection and
fixes the unit circle pointwise.

\lead{The cut by horizontal planes}
Writing $w=e^{\rho+\ii\varphi}$ and $b=2t(1+d)$, we obtain the following expressions
for the height $Z$ and the conformal length factor $\mu$,
\begin{equation}\label{eq:rawheight}
 \begin{aligned}
 Z&=a\rho+b\sinh\rho\cos\varphi+d\sinh(2\rho)\cos(2\varphi),\\
 \mu&=(|P|^2+|Q|^2)/2\\
    &=(1+d^2)\cosh(2\rho)+t^2+b\cosh\rho\cos\varphi+2d\cos(2\varphi).
 \end{aligned}
\end{equation}
Throughout the collar $|\rho|\le0.1$ we have $Z_\rho\ge
a-b\cosh(0.1)-2|d|\cosh(0.2)>0.78$. In particular, $PQ\ne0$, and each level $|Z|\le
a/20$ is a unique graph over $\varphi$ within this collar. The resulting annulus is
proper in the open slab and extends regularly across both boundary curves.

\lead{Two families of curves}
Integrating the conformal length factor along the original parameter circles gives
\[
 L_{\rm raw}(\rho)=\int_0^{2\pi}\mu\,\dd\varphi
       =2\pi\big[(1+d^2)\cosh(2\rho)+t^2\big].
\]
These circles therefore satisfy $L_{\rm raw}''(0)/L_{\rm raw}(0)=4-4t^2/a<4$. To
understand why this inequality does not describe the horizontal sections, observe that
$Z_\rho(0,\varphi)=q_0(\varphi)$ varies with the angle, so the nearby parameter
circles cannot lie in horizontal planes. More precisely, we have
\[
 q_0=|P|^2=a+b\cos\varphi+2d\cos(2\varphi),\qquad
 N=\Re(wP'(w)\overline P)=1-d^2+t(1-d)\cos\varphi
\]
along the waist. The conjugate angle associated with physical height satisfies
$\dd\theta/\dd\varphi=q_0/a$, so differentiation of $v=-2\arg P$ yields
\begin{equation}\label{eq:waistdata}
 v_\theta=-\frac{2aN}{q_0^2},\qquad
 V=\frac4a\av{\frac{(q_0^2-aN)^2}{q_0^3}}_{\!\varphi}.
\end{equation}
The two points $\varphi=0,\pi$ differ by $\pi$ in the conjugate angle, yet their phase
slopes $-2a(1-d)/(1+d\pm t)^3$ are distinct. Consequently $V>0$ for every $t$ in the
stated range, and the waist cannot be traversed twice in the constant-speed parameter
$\theta$.

\lead{Constant terms after the change of coordinate}
On the waist we have $\widehat G_-=\sqrt a\,P/|P|$ up to sign, so its mean with
respect to $\theta$ is $\av{P\sqrt{q_0}}_{\varphi}/\sqrt a$ with the same choice of
sign. The imaginary part vanishes by parity. To prove positivity of the real part
before the sign choice, pair $x=\cos\varphi$ with $-x$ for $x>0$. Since $\Re
P=t+(1+d)x$ and $q_0(x)-q_0(-x)=2bx>0$, the weighted sum of the paired real parts is
positive. The other mean is its conjugate up to sign, so neither mean vanishes. By
\eqref{eq:factor} the two transformed equalities therefore cannot hold simultaneously.

\lead{Size of the discrepancy}
Taking $t=1/10$ gives $a=40401/40000$ and a length ratio of $160004/40401$ for the
original parameter circles. The first cosine coefficient of $q_0^2-aN$ equals
$R_1=2b(a+d)-at(1-d)=4775879/16000000$, so Parseval's formula and the bound
$q_0\le(1+t+|d|)^2$ imply
\[
 V\ge\frac{2R_1^2}{a(1+t+|d|)^6}
    =\frac{456180404452820000}{4707016893043055721}>0.0969.
\]
For the horizontal sections we thus have $L''(0)/L(0)>4.0969$. Retaining all the
harmonics in this rational estimate, the program \texttt{verify\_winding.py} gives the
stronger bound $V\ge51713142327650224/523001877004783969$.

The moment calculation in Appendix~\ref{app:direct} yields the more precise enclosures
\[
 \begin{aligned}
  0.18838187304144277&<V<0.18838187304144278,\\
  3.72023843613956341&<\Delta_4<3.72023843613956342 .
 \end{aligned}
\]
To compare the two contributions to the area bound at $r=1/20$, set
\[
 J_{\rm low}=\frac{\mathcal B(\sqrt{4+V},r)-\mathcal B(2,r)}{\pi},
 \qquad R_4=\frac{4a^2r^5}{15}\Delta_4 .
\]
The two contributions satisfy $J_{\rm low}>0.00003216097$ and
$R_4>0.00000031626692525$. Evaluating their sum by interval arithmetic before
rounding, we obtain from Corollary~\ref{cor:fourth}
\[
 \frac{A_X(r)-A_{2,a}(r)}{\pi}
 \ge J_{\rm low}+R_4>0.00003247723801119 .
\]
As an independent check, integrating $\mu^2$ between the height cuts in
\eqref{eq:rawheight} gives an area gap divided by $\pi$ of $0.00003247863637102753813$
to within $10^{-23}$. The strict sign for the entire reflected family follows directly
from \eqref{eq:globalwaist} without numerical integration.

\subsection{A nonsymmetric annulus}\label{sec:asymmetric}
The obstruction to simultaneous equality in the Laurent calculation leaves a separate
question, namely whether the annulus asserted to exist in \cite[Theorem~3.1]{M} can be
constructed without reflection symmetry. Working directly in the height coordinate
gives an affirmative answer.

\begin{proposition}\label{prop:asymmetric}
There exists a properly immersed minimal annulus of degree two with vertical flux that
is not a double cover and whose horizontal lengths satisfy $L''(s)<4L(s)$ throughout
its height interval.
\end{proposition}
\begin{proof}
In the height coordinate take $w=e^{s+\ii\theta}$, $t=1/10$, $d=-1/200$ and
\[
 P=w+t+dw^{-1},\qquad g=10P^2,\qquad \omega=\frac{\dd w}{w}.
\]
The height equals $s$. In a collar of $|w|=1$ the term $w$ dominates in $P$, ensuring
regularity and giving $g$ degree two. The constant term of $P^2$ vanishes by
construction. Moreover, both roots of $w^2+tw+d$ lie inside the unit circle by
Rouch\'e's theorem, so $1/P=\sum_{j\ge1}b_j w^{-j}$ with $b_1=1$ near that circle.
Hence $1/g$ also has zero constant term, giving closure and flux $(0,0,2\pi)$. The
presence of $2tw$ in $P^2$ rules out $\pi$-periodicity of the Gauss map.

Applying Parseval's formula to the two factors gives
\[
 \frac{L(s)}{\pi}
 =10(e^{2s}+t^2+d^2 e^{-2s})
       +\frac1{10}\sum_{j\ge1}|b_j|^2e^{-2js}.
\]
On the unit circle the bound $|w(1/P)'|\le M=(1+|d|)/(1-t-|d|)^2$ implies $\sum
j^2|b_j|^2\le M^2$, of which the term with $j=1$ contributes one. We therefore have
\begin{align*}
 \frac{L''(0)-4L(0)}{4\pi}
 &=-10t^2+\frac1{10}\sum_{j\ge2}(j^2-1)|b_j|^2\\
 &\le -10t^2+\frac{M^2-1}{10}
 =-\frac{218605681}{5133128405}<0 .
\end{align*}
By continuity the strict inequality persists on a sufficiently small interval $|s|<h$.
Restriction to this interval gives a proper immersion in the open slab, and a
homothety scales the height and flux together while preserving the inequality in the
dimensionless height coordinate.
\end{proof}

At the middle level we have $|g|\ge10(1-t-|d|)^2>1$ and
$v_\theta=2(1-d^2+t(1-d)\cos\theta)/|P|^2>0$. Consequently $L'(0)>0$ by
$u_s=v_\theta$, and $L(0)>2\pi$, whereas the centered double cover satisfies $L'(0)=0$
and $L(0)=2\pi$. The initial data thus differ in both respects, which explains why a
smaller value of $L''/L$ alone need not lead to a smaller area.

The geometry of the middle section provides a further check that it is traversed only
once. At $\theta=0,\pi$ the two oriented tangents agree, but the respective signed
curvatures are
\[
 \frac{40(1-d^2\pm t(1-d))}{1+100(1+d\pm t)^4}.
\]
One of these curvatures is below $0.31$ and the other above $0.55$. Since the tangent
angle is strictly increasing with total change $4\pi$, a double traversal would have
to give the same curvature at the two points. Continuity preserves the distinction for
all sufficiently small $|s|$.

\section{Area of the image}\label{sec:image}
The role of multiplicity deserves separate consideration. In the proof of
\cite[Theorem~2.2]{M} the area is multiplied by the covering degree, whereas the proof
of \cite[Theorem~3.4, pp.~1117--1119]{M} expresses the partial areas in terms of
$\mathcal H^2$ of the image, and \cite[Proposition~3.3, pp.~1116--1117]{M} uses
$\mathcal H^1$ for length. These conventions give different values on a multiple
cover. We show that either convention, applied consistently, rules out the proposed
strict improvement.

\subsection{The number of coincident sheets}
Write $A_{\rm im}(X)=\mathcal H^2(X(\Sigma))$ for the area of the image of the
parameter annulus $\Sigma$. Whenever the parametrized area is finite, there is an
integer $d\ge1$ such that
\begin{equation}
 A(X)=d A_{\rm im}(X),\qquad k=d\,k_{\rm red}.
 \label{eq:sheets}
\end{equation}
To prove this assertion in the height cylinder, suppose that two open patches have the
same image germ. Local inversion produces an isometry of the induced metric that
preserves height and is conformal or anticonformal in the cylinder coordinates. Since
its first coordinate is $s$, the second is either $\theta+\beta$ or $-\theta+\beta$.
Real analyticity extends this local symmetry to the entire cylinder. A reflection
would force $X_\theta=0$ at a fixed point, so all such symmetries are rotations. Their
group is closed and, by regularity, finite.

Passing to the quotient by these $d$ rotations gives an immersion with no distinct
patches having the same image germ. Two distinct local analytic sheets meet in a set
of zero two-dimensional measure, as follows by writing them as graphs over a common
plane and applying the zero-set theorem to their difference. A countable cover by such
charts suffices, so the area formula yields \eqref{eq:sheets}. The winding number of
the original annulus is $d$ times that of the quotient, and its vertical flux is
likewise $d$ times that of the quotient.

For a proper immersion it suffices to assume that the image has finite area. At each
parameter point count the preimages with the same image germ. Properness and local
injectivity make the fiber finite, and the preimage of a sufficiently small target
ball lies in the finitely many sheet charts around this fiber. Equal analytic germs
agree nearby, while distinct ones cannot coincide on an open patch. The count is
therefore locally constant and hence constant on the connected domain. The area
formula now gives finite parametrized area. In the compact case the boundary curves
contribute zero two-dimensional measure.

\subsection{Consequences}
When $m>0$, the covering degree $d$ divides $m$. At fixed $\Fv$ the image area is
consequently at least $A_{m,a}/d\ge A_{m,a}/m$, with the last value attained by the
$m$-fold cover. Allowing the flux to vary and passing to the one-sheeted quotient
gives the sharp image-area factor $1$ in every nonzero degree and $C_*$ in degree
zero. Repeated covers of the degree-zero minimizer have the same minimizing image.

In the case $m=2$ the image of the comparison surface has area $A_{2,a}/2$, whereas a
genuine noncover has $d=1$ and area strictly greater than $A_{2,a}$. One may also
assign the entire flux $F_3$ to a single traversal of a centered catenoid, in which
case the waist radius equals $a$. Its area per unit height is then $F_3\cosh^2(y/a)$,
strictly less than $F_3\cosh^2(2y/a)$ for $y\ne0$. Under this convention too the
catenoidal comparison surface has smaller area.

\lead{Length on an image}If a regular analytic closed plane curve parametrized by arclength repeats an arc,
analytic continuation extends the identification to the whole curve. A reflection of
arclength would force the velocity to vanish at a fixed point, so the identification
is a translation and the number of traversals divides the turning number. For $|k|=2$
the image length is consequently at least half the parametrized length. Thus for a
reflected noncatenoidal immersion satisfying \eqref{eq:waist} and for $0<|s|<h$,
\[
 L_{\rm im}(s)\ge L(s)/2>L_{2,a}(s)/2 .
\]
The expression on the far right is precisely the length of the image of the centered
double cover at the same height.

\appendix
\section{Details of the numerical certificate}\label{app:arith}
The finite computations enter the proof through the width exclusion in
Lemma~\ref{lem:width}, the coefficient and endpoint estimates of \sect{sec:quadratic},
and the enclosures in Lemma~\ref{lem:reference} and \sect{sec:attain}. All endpoints
used in the tests are rational decimals. The exact coefficients in
\texttt{sharp\_coefficients.txt} form part of the proof and specify the reference
polynomial completely. The shorter decimal values in the introduction serve only to
indicate their size.

\Needspace{10\baselineskip}
\subsection{Reproduction}
To reproduce the finite calculations, run the following commands in the \texttt{anc}
directory using Python 3.11 or later with assertions enabled.
\begin{verbatim}
python3 verify_sharp.py
python3 recheck.py
python3 verify_winding.py
python3 verify_cofactor.py
python3 verify_residual.py
python3 direct_area.py
python3 verify_comparison.py
\end{verbatim}
The first two programs evaluate the polynomial certificate from the same input using
different interval calculations, the first in fixed-point arithmetic and the second
with directed decimal rounding. The third checks the rational example of
\sect{sec:example}.

The fourth program differentiates the signed minors of the five products by
multilinearity. At $g=1$ it divides the two output vectors by the common spinor value
$P=Q$ to verify both rows of \eqref{eq:split} and the nonaligned example in
\sect{sec:obstruction}. It also checks the two rational margins in
Corollary~\ref{cor:critical}. The derivations in the text establish the identities for
general parameters.

The fifth program differentiates the boundary series at fixed $B,Y$ and computes the
second and fourth moments of the waist tangent. The sixth integrates the metric in the
original Laurent coordinate and checks the rational bound in
Proposition~\ref{prop:asymmetric}, while the seventh verifies the endpoint estimates
of \sect{sec:quadratic} using exact fractions. All seven programs use only the Python
standard library and perform their tests before rounding the results for display.

Two optional programs are supplied for illustration. The numerical comparison in
\texttt{crosscheck.py} uses NumPy and SciPy, while \texttt{sections.py} uses NumPy and
Matplotlib to generate Figure~\ref{fig:levels}. Neither is required for the proof.

\subsection{Fixed-point enclosures}
At the fixed-point scale $10^{89}$, outward rounding of products, reciprocals and
square roots is implemented by integer floor, ceiling and square root operations. For
the exponential we divide the argument by a power of two until $|x|<1/8$, evaluate the
Taylor series through degree 51 with a remainder bounded by $10^{-88}$, and recover
the original exponential by repeated squaring.

\lead{Width test}To enclose $\varpi^*/\pi^2$ we use the identity $\varpi^*=32(2m-1)E(m)^2$ of
\cite[(1.2)]{Miura}. The elliptic parameter $m$ is determined by $K(m)=2E(m)$, where
$K,E$ denote the complete elliptic integrals. With $a_j=\binom{2j}{j}^2/16^j$ their
normalized series are $2K/\pi=\sum a_jm^j$ and $2E/\pi=1-\sum_{j\ge1}a_jm^j/(2j-1)$.
Truncating at $j=120$ leaves tails bounded respectively by $m^{121}/(1-m)$ and by this
quantity divided by 241. These estimates bracket $m$ in $(.8261147,.8261148)$ and give
$8(2m-1)(2E/\pi)^2>2.848$, with monotonicity permitting the two factors to be bounded
at opposite endpoints.

\lead{Angular and width tests}For the endpoint tests in \sect{sec:squares} we evaluate, for $n\le3$, the series for
$d_n$ through degree 30. Since $2nh<6$, twice the term of degree 32 bounds the
remaining positive terms. Differentiating the retained series gives a lower bound for
$d_n'$. To enclose $p_3$ we multiply the squares of the proposed endpoints by $d_3$
and compare the results with one. The bound $3\coth(1.53)<3.30$ follows from
$e^{3.06}>21$ by truncating the exponential series at degree 13. The mixed angular
estimate uses $3.14<\pi<3.1416$, and the check of $J_2$ in \sect{sec:flux} uses the
alternating series through $k=9$.

The function \texttt{support()} in \texttt{verify\_sharp.py} also verifies the
amplitude exclusions in \sect{sec:reduce}. On each interval of length $.001$, it
evaluates the positive series for $d_1,d_2$ through degree $48$ to obtain lower bounds
and uses the right endpoint to bound $5.08h-2$ from above.

The determinants and pivots reported by the first two programs concern a related
quadratic form and are supplementary diagnostics. The two completions of squares in
\sect{sec:squares} rely only on the endpoint estimates derived there, which
\texttt{verify\_comparison.py} verifies directly from the reference intervals in
\sect{sec:bounds}.

\lead{Catenoid normalization}Taking $T_0=2.39935728051546766783273969728228388$, we find that
$T\sinh(T/2)-2\cosh(T/2)$ has opposite signs at $T_0$ and $T_0+10^{-35}$. Evaluation
of $f$ on the intervening interval gives
\[
 1.36566469605731940071 < f_c < 1.36566469605731940072 .
\]
To verify \eqref{eq:main}, the program retains the full interval before rounding and
enlarges the polynomial value of $F$ by $10^{-24}$ on each side, which covers the
uncertainty established in \sect{sec:attain}.

\subsection{A second implementation}
The second implementation, \texttt{recheck.py}, is independent of the first program.
It uses 100-digit decimal intervals with directed rounding, enclosing square roots and
exponentials by neighboring representable numbers. It computes the exponential of the
full two-sided series in a single calculation. For the exponent $Z$ on the outer
boundary, the program evaluates the degree-30 Taylor polynomial of $\exp(Z/1024)$ and
squares the result ten times, retaining $|j|\le1200$.

Coefficients are represented at integer scale $10^{89}$. Packing the signed
coefficients into centered base-$2^{768}$ digits allows exact convolution before
rescaling, with the program verifying at each multiplication that no carry can pass
between digits.

In the weighted absolute coefficient norm with exponent $.15$ we have $\|Z\|<6$, and
every exact intermediate sum in the nested Taylor evaluation has norm less than two.
At each step the new unweighted error is bounded by $.01$ times the previous error
plus $2e^{-180}+10^{-84}$, including rounding of the inputs and outputs. Starting with
zero rounding error, we carry out all 30 steps before adding $10^{-100}$ for the
omitted Taylor tail. At squaring step $j$ the new error is bounded by
\[
  (2\exp(6\cdot2^j/1024)+1)\epsilon_j+e^{6-180}+10^{-84}
\]
as follows by comparing the projected result with the next exact exponential. This
gives a final unweighted error below $1.1\cdot10^{-69}$. For correlations with
$n>2400$ the error with fourth-power weighting is at most $20 e^{12}2400^4
e^{-360}<10^{-130}$. On the retained modes, the input masses are below 404, so the
weighted errors in the cubic gradient norm are less than $10^{-48}$.

A single correlation of the bilateral array gives all components of the gradient, and
the endpoint energy yields the width derivative directly. For the moment estimates
this implementation projects onto odd Legendre polynomials, avoiding the Gram matrix
inversion used in the first calculation.

\lead{Propagation to the integrals}Denote the unweighted coefficient error by $e$. Since each array has absolute sum
below $404$, the errors in the squared norm and in the convolution are each bounded by
$808e$. The error in the squared norm of the convolution is consequently at most
$2(404)^2(808e)$. For the moments, each integral kernel on $[-1,1]$ is bounded by two,
giving the bound $4(808e)$.

In the gradient calculation we include the constant entry $A_0+\hat\lambda/2$ in $W$,
whose full norm is less than $406$. The two shifted products together then contribute
at most $2(406e+404(e+1201\cdot2\cdot10^{-89}))$. Since these estimates apply to the
complete arrays, the only frequency factors needed are the explicit powers in the
weighted norms.

The endpoint calculations give $2d_2-\lambda>.00127$ and $4-\lambda>.00125$. The table
below records conservative upper bounds from the second implementation, with the last
two rows referring to the polynomial before passage to the limit.

\begin{center}
\small
\begin{tabular}{@{}lrr@{}}
\toprule
Quantity & Upper bound & Bound used\\
\midrule
$|\hat C|$ & $8.28\cdot10^{-53}$ & $2\cdot10^{-48}$\\
$|L_h|$ & $2.07\cdot10^{-52}$ & $2\cdot10^{-43}$\\
$\sum |L_n|$ & $1.46\cdot10^{-39}$ & $2\cdot10^{-34}$\\
$\sum n^3|L_n|$ & $6.69\cdot10^{-32}$ & $2\cdot10^{-26}$\\
$\big(\sum_{n\ge3}\int_0^1 S_n^2\ddt\big)^{1/2}$ & $.369124$ & $.38$\\
$\sum_{n\ge3}|\hat b_n|\cosh(n\hat h)$ & $.191491$ & $.192$\\
$\sum_{n\ge3}n|\hat b_n|\cosh(n\hat h)$ & $.849950$ & $.851$\\
\bottomrule
\end{tabular}
\end{center}

\subsection{A direct check of the width derivative}
As a check on \eqref{eq:widthconversion}, we differentiate the series directly at
fixed $B,Y$, following \texttt{verify\_residual.py}. A dot denotes this derivative
with respect to $h$ evaluated at the reference. If $\mu_1=0$ and $\mu_n=v_n'(\hat
h)/v_n(\hat h)$ for odd $n\ge3$, then $\dot c_n=(n-\mu_n)c_n$. Since $\dot t=-2t$,
differentiation of the entire exponent of \sect{sec:polynomial} yields
\[
 \dot A_j=\tfrac12\sum_n\big(\dot c_n A_{j-n}
                       +(2nc_n-\dot c_n)t^n A_{j+n}\big).
\]
With $w_0=1$, $\dot w_0=0$ and $\dot w_j=(2t^{2j}-w_j)/\hat h$ for $j>0$, the width
residual takes the form
\[
 e_h=\sum_{j\ge0}\big(2w_jA_j\dot A_j+\dot w_j A_j^2\big)
              +\hat\lambda\dot A_0-\frac{1+\hat E}{\hat h}.
\]
In particular, the derivative of the period contributes to the residual when $Y$ is
held fixed.

When evaluating the split coefficient formula we impose $j+k\le M=1300$ and $k\le190$
for $j\ge0$ and enlarge each retained coefficient interval by the sum of the two error
bounds $e^{6-.15M}+e^{12-382\hat h}<10^{-80}$. The discarded mass of the full Laurent
series is less than $\delta=e^{6-.15M}$. Since the full and projected arrays each have
absolute sum below $404$ and the differentiated exponent has absolute sum below
$13000$, replacing the two inputs in the product of $A$ and $\dot A$ costs at most
$2\cdot404\cdot13000\delta$ before multiplication by scalar factors.

The weights satisfy $|w_j|\le1$ and $|\dot w_j|<5$. For the chain rule calculation we
also use $\sum|c_n|<12$, $n\le355$ and $\mu_n<n+2$. Together these bounds allow a
truncation error of $10^{12}\delta<10^{-67}$ in each calculation, and both interval
evaluations give
\[
                -3.408\cdot10^{-52}< e_h <-3.407\cdot10^{-52}.
\]
The two evaluations share the same integer interval operations. A separate computation
in \texttt{recheck.py} verifies the bounds on $L_h,L_n$ used in the analytic
conversion.

\Needspace{9\baselineskip}
\section{Direct checks of the reflected perturbation}\label{app:direct}
We quantify the improvements in \sect{sec:example} by evaluating the waist moments and
integrating the original metric independently. The length and area comparisons in
\sect{sec:comparison} were established analytically and require no numerical
quadrature.

\subsection{The phase variance}
With $t=1/10$ and the notation of \eqref{eq:waistdata}, averaging $v_\theta^2$ in the
conjugate angle gives
\[
 V=4a\av{N^2/q_0^3}_{\varphi}-4.
\]
Write $q_0/a=1+y$, where $|y|\le(b+2|d|)/a<R=0.21$. Truncating the binomial series for
$(1+y)^{-3}$ at degree 64 leaves a tail bounded in absolute value by
\[
             \binom{67}{2}R^{65}/(1-68R/66).
\]
Indeed, the ratio of successive majorants is at most $68R/66$ from the first omitted
term onward. Multiplying the error bound by $(1-d^2+t(1-d))^2$ accounts for the
numerator $N^2$. The retained integrand is a polynomial in $\cos\varphi$, whose odd
moments vanish and whose moments of order $2j$ equal $4^{-j}\binom{2j}{j}$. Inserting
the factor $4/a^2$ and the constant term $-4$ gives the enclosure of $V$ reported in
\sect{sec:example}. The program \texttt{verify\_residual.py} also evaluates the lower
bound in \eqref{eq:globalwaist}.

\subsection{Computing the fourth moment}
For the fourth moment it is convenient to regard $N$ and $q_0$ as polynomials in
$c=\cos\varphi$ and to introduce
\[
 S(c)=(1-c^2)\big(N'(c)q_0(c)-2N(c)q_0'(c)\big)^2+4N(c)^4.
\]
Here primes denote differentiation with respect to $c$. Applying the operator
$\partial_\theta=(a/q_0)\partial_\varphi$ to the first identity in
\eqref{eq:waistdata}, we obtain
\[
 v_{\theta\theta}
 =-2a^2\frac{(\partial_\varphi N)q_0-2N\partial_\varphi q_0}{q_0^4}.
\]
Changing variables by $\dd\theta=(q_0/a)\dd\varphi$ in Parseval's identity now yields
\[
 M_4=\av{v_{\theta\theta}^2+v_\theta^4}_{\theta}
    =4a^3\av{S(c)/q_0^7}_{\varphi}
    =\frac4{a^4}\av{S(c)(1+y)^{-7}}_{\varphi}.
\]
We integrate the terms $(-1)^j\binom{j+6}{6}S(c)y^j$ for $0\le j\le80$ using the same
cosine moments as above. If $\|S\|_1$ denotes the sum of the absolute values of the
coefficients of $S$, the truncation error in $M_4$ is at most
\[
 \frac{4\|S\|_1}{a^4}\binom{87}{6}
 \frac{R^{81}}{1-88R/82}.
\]
This follows because the ratio $(j+7)R/(j+1)$ of consecutive majorants decreases for
$j\ge81$. The resulting enclosure is $21.26278115056170787<M_4<21.26278115056170788$.
With interval arithmetic, \texttt{verify\_residual.py} then subtracts $(4+V)^2$ and
evaluates the refined bound $J_{\rm low}+R_4$ of \sect{sec:example}.

\subsection{Area between the original height cuts}
For an independent calculation of the area we return to the metric in
\eqref{eq:rawheight}. Given $0<r\le1/20$, let $R(\varphi)$ be the upper cut determined
by $Z(R(\varphi),\varphi)=ar$. Since $Z$ is odd in the radial coordinate, the lower
cut is $-R(\varphi)$. Writing $U=1+d^2$, $B=b\cos\varphi$ and
$C=t^2+2d\cos(2\varphi)$, we find $A_X(r)/\pi=4\av{J}_{\varphi}$, where
\begin{align*}
 J&=\int_0^R\big(U\cosh(2\rho)+B\cosh\rho+C\big)^2\,\dd\rho\\
  &=\left((U^2+B^2)/2+C^2\right)R+\tfrac18 U^2\sinh(4R)\\
  &\quad +(B^2/4+UC)\sinh(2R)
      +UB\big(\tfrac13\sinh(3R)+\sinh R\big)+2BC\sinh R .
\end{align*}

\lead{Quadrature error}
To control the error of angular quadrature we continue the equation for the upper cut
to the strip $|\operatorname{Im}\varphi|\le1$. There the map
\[
 \rho\longmapsto r-\big[B\sinh\rho+d\cos(2\varphi)\sinh(2\rho)\big]/a
\]
has, on the disk $|\rho|\le0.1$, a derivative whose modulus is bounded by
\[
 \big(b\cosh(1)\cosh(0.1)+2|d|\cosh(2)\cosh(0.2)\big)/a<0.36 .
\]
Since the image lies in $|\rho|<0.086$, uniform iteration yields a periodic
holomorphic root. The expression for $\mu$ in \eqref{eq:rawheight} extends
analytically with $|\mu|<1.4$, so integration along the radial segment gives
$|J|<1/5$. Shifting the contour then bounds the Fourier coefficients of the primitive
by $e^{-|n|}/5$.

An equispaced mean over $N$ nodes retains only frequencies divisible by $N$. Summing
the resulting geometric series bounds the quadrature error in $A_X(r)/\pi$ by
$8/[5(e^N-1)]$, which is less than $4\cdot10^{-28}$ for $N=64$.

\lead{Interval evaluation}
The program \texttt{direct\_area.py} uses integer intervals at scale $10^{52}$,
encloses the quadrature nodes by half-angle identities and checks the residual signs
at both ends of each root bracket. For $|x|\le2/5$ it evaluates the series of $\sinh
x$ through degree 39 with a tail bound of $2(2/5)^{41}/41!$. It also verifies the
strip estimates and uses $e>27/10$ in the allowance for quadrature error. For $t=1/10$
and $r=1/20$ the 64-node calculation gives the following outward bounds, with the
difference formed before rounding.
\begin{center}
\small
\begin{tabular}{@{}lrr@{}}
\toprule
Quantity & Lower bound & Upper bound\\
\midrule
$A_X(r)/\pi$&0.20474404059193767934383&0.20474404059193767934384\\
$A_{2,a}(r)/\pi$&0.20471156195556665180570&0.20471156195556665180571\\
$(A_X(r)-A_{2,a}(r))/\pi$&0.00003247863637102753813&0.00003247863637102753814\\
\bottomrule
\end{tabular}
\end{center}
Doubling the number of nodes to 128 produces a nested interval for the difference. The
control calculation at $t=0$ encloses zero, while three tests with smaller $t$ or $r$
give strictly positive differences. As a further diagnostic, the optional program
\texttt{crosscheck.py} solves for both boundary curves and integrates the norm of the
cross product of the tangent vectors by floating-point quadrature.

\Needspace{17\baselineskip}
\section*{Research origins and acknowledgment of AI assistance}
The author used the mathematical architecture developed in his 2019
preprint~\cite{Z}, based on his own cofactor operator $\Hop$ and its
alignment condition, as the investigative framework for further research
conducted with the assistance of OpenAI's ChatGPT. The author initiated
and directed this investigation, beginning with the question of whether
the alignment property of $\Hop$ could yield a sharp conformal modulus
inequality for minimal annuli. Sections~\ref{sec:origin}
and~\ref{sec:geometry} explain how this research direction led to the
geometric comparisons established in the present work.

Within this framework, the author employed ChatGPT to investigate
extensions through the Weierstrass representation, develop and examine
analytical arguments, investigate candidate extremizers, construct and
test numerical verification programs, review relevant literature, and
assist in drafting and revising the manuscript.

\end{document}